\documentclass[12pt]{amsart}

\usepackage[usenames,dvipsnames,svgnames,table]{xcolor}
\usepackage{graphicx}
\usepackage{inputenc}
\usepackage{amsmath, latexsym, amsfonts, amssymb, amsthm, amscd, stmaryrd}
\usepackage{hyperref}
\usepackage{xcolor}

\usepackage{caption}
\usepackage{subcaption}
\usepackage{float}

\usepackage[left=3cm, right=2.5cm, top=2.5cm, bottom=2.5cm]{geometry}

\newtheorem{proposition}{Proposition}
\newtheorem{lemma}{Lemma}

\newtheorem{teo}{Theorem}

\newcommand{\p}{\mathbb{P}}

\newcommand{\e}{\mathbb{E}}

\newcommand{\Pro}[1]{\mathbb{P}\left(#1\right)}

\begin{document}

\title[GW processes in varying environments]{Yaglom's limit for critical Galton-Watson processes in power-law tail varying environments.}
 
  \author{Natalia Cardona-Tobón}
 \address{Departamento de Estadística, Universidad Nacional de Colombia, Carrera 45 No 26-85, 111321 Bogot\'a D.C., Colombia}
 \email{ncardonat@unal.edu.co}

 \author{Simon C. Harris}
\address{Department of Statistics, University of Auckland, Private Bag 92019, Auckland 1142, New Zealand}
\email{simon.harris@auckland.ac.nz}

\author{Sandra Palau}
\address{IIMAS, Universidad Nacional Aut\'onoma de M\'exico. CDMX, 04510, Ciudad de M\'exico, M\'exico}
\email{sandra@sigma.iimas.unam.mx}
 
 \author{Juan Carlos Pardo}
\address{CIMAT A.C. Calle Jalisco s/n. C.P. 36240, Guanajuato, Mexico}
\email{jcpardo@cimat.mx}
\begin{abstract}
We study critical Galton--Watson processes in varying environments whose offspring probability generating functions are of the form
\[
f_n(s)= 1- f_n'(1)(1-s) + C_n(1-s)^{1+\alpha}\ell_n(1-s), \qquad s\in[0,1], \quad n\ge 1,
\]
where $\alpha \in (0,1]$, $C_n>0$, and $\ell_n$ is a function, normalised by $\ell_n(1)=1$, with a finite and strictly positive limit $\ell_n(0)$ at $0^+$. 
Under the condition that $\ell_n(u\theta_n)/\ell_n(0)$ converges to $1$, as $u\downarrow0$, uniformly  in $n$ where $\theta_n=(1+f_n'(1))^{-1}$,
 we characterise criticality and establish a Yaglom limit.
That is, in the critical regime, the population size at generation $n$, renormalised by the survival probability, and conditioned on survival converges in distribution towards a random variable whose Laplace transform is of the form 
\[
1-\left(\frac{1}{1+\lambda^{-\alpha}}\right)^{1/\alpha},
\qquad \lambda> 0.
\]
Our study extends recent results obtained by Kersting \cite{kersting2020unifying} when the environment has finite second moments; and Sagitov and Zhumayev \cite{SZ} for the class of power-fractional distributions. 
\end{abstract}

\maketitle


\bigskip


 \vspace{0.5cm}

\section{Introduction}

Let $(\Omega,\mathcal{F},\mathbb{P})$ be a probability space supporting a family $(\chi_i^{(n)},i,n\geq 1)$ of independent random variables. A varying environment is a sequence $(q_n,n\geq 1)$ of probability measures on $\mathbb{N}_0:=\{0,1,2,\ldots\}$. We say that $Z=(Z_n, n\geq 0)$ is a Galton–Watson process in a varying environment (GWVE) if it is defined recursively by
$$ Z_0=1\qquad \mbox{and} \qquad Z_n
:=\underset{i=1}{\overset{ Z_{n-1}}{\sum}}\chi_{i}^{(n)}, \qquad \textrm{ for }\quad n\geq 1,$$
where the offspring random variables satisfy
\[
\mathbb{P}(\chi_i^{(n)}=k)=q_n(k),
\qquad k\in\mathbb{N}_0,\quad i,n\geq 1.
\]
Thus, $\chi_i^{(n)}$ represents the number of offspring produced by the $i$-th individual in generation $n-1$. In particular, all individuals in a given generation reproduce according to the same offspring distribution, although this distribution may vary from one generation to the next.

For each $n\geq 1$, let $f_n$ denote the probability generating function (p.g.f.) associated with the offspring distribution $q_n$, namely
\[
f_n(s):=\mathbb{E}[s^{\chi_i^{(n)}}]
=\sum_{k=0}^{\infty}s^kq_n(k),
\qquad 0\leq s\leq 1.
\]
By the branching property, the probability generating function of $Z_n$ is given by the iterated composition
\[
f_{0,n}(s):=\mathbb{E}[s^{Z_n}]
=f_1\circ f_2\circ\cdots\circ f_n(s),
\qquad \textrm{for}\quad 0\leq s\leq 1,\quad\textrm{and}\quad n\geq 1,
\]
where $\circ$ denotes function composition.

Throughout, we assume that the offspring means $f_n'(1)$ are finite and positive, and we write
\[
\mu_0:=1,\qquad
\mu_n:=\prod_{k=1}^{n}f_k'(1),\qquad n\geq 1,
\]
so that $\mathbb{E}[Z_n]=f_{0,n}'(1)=\mu_n$. For further background on Galton–Watson processes in varying environments, we refer the reader to the monograph of Kersting and Vatutin \cite{kersting2017discrete}.

GWVEs can exhibit extraordinary behaviors not observed in ordinary GW processes, such as possessing multiple rates of growth (see for instance MacPhee and Schuh \cite{macphee1983galton}). As explained by Kersting \cite{kersting2020unifying}, these exotic possibilities can be precluded by the following regularity condition: 
 there is a finite constant $c$ such that for all  $n\ge 1$
\begin{equation}\label{eq_cond_kersting0}
\mathbb{E}\left[\left(\chi_{1}^{(n)}\right)^2\mathbf{1}_{\{\chi_{1}^{(n)}\ge 2\}}\right]\leq c \mathbb{E}\left[\chi_{1}^{(n)}\mathbf{1}_{\{\chi_{1}^{(n)}\ge 2\}}\right]\mathbb{E}\left[\chi_{1}^{(n)}\Big|\chi_{1}^{(n)}\ge 1\right].
\end{equation} 
We say that a GWVE is regular if it satisfies the above inequality. 
This assumption is relatively mild and is satisfied, for example, by probability generating functions 
corresponding to Poisson, binomial, hypergeometric, geometric, linear fractional, or negative binomial distributions,  without any parameter restrictions.

According to Kersting \cite{kersting2020unifying}, in order to deduce a classification of  GWVEs  which connects to  the notion used for classical GW we require the following extension of condition \eqref{eq_cond_kersting0}: for every $\epsilon>0$, there is a finite constant $c_\epsilon$ such that for all  $n\ge 1$
\begin{equation}\label{eq_cond_kersting}\tag{$\star$}
\mathbb{E}\left[\left(\chi_{1}^{(n)}\right)^2\mathbf{1}_{\{\chi_{1}^{(n)}>c_\epsilon(1+\mathbb{E}[\chi_{1}^{(n)}])\}}\right]\leq \epsilon \mathbb{E}\left[\left(\chi_{1}^{(n)}\right)^2\mathbf{1}_{\{\chi_{1}^{(n)}\geq2\}}\right].
\end{equation} 
The above conditions require the finiteness of the second moments.

It turns out that under condition \eqref{eq_cond_kersting}, the behaviour of a GWVE   is essentially dictated
by two sequences  $(\mu_n, n\geq 0)$ and $(a_n, n\geq 0)$;  where, the second is defined as 
\begin{equation*}\label{def:an}
a_0=1, \qquad \mbox{and}\qquad a_n:= \frac{\mu_n}{2}\sum_{k=1}^{n}\frac{1}{\mu_{k-1}}\frac{f_{k}''(1)}{f_{k}'(1)^2},\qquad n\geq 1.
\end{equation*}
Using both sequences, the family of regular GWVE can be classified into four separate regimes:  {\it subcritical, critical, supercritical and asymptotically degenerate}. In the latter,   the process may freeze in a positive state. For complete details  about such classification, we refer to \cite[Proposition 1]{kersting2020unifying}. 

In this manuscript we are interested in critical GWVE. Following Kersting \cite{kersting2020unifying}, we shall say that
a process is {\it critical} if extinction occurs almost surely, while the conditional mean population size given survival tends to infinity. In other words, 
\begin{equation}\label{eqcritical}
\underset{n\rightarrow\infty}{\lim}\mathbb{P}(Z_n>0)=0 \qquad \mbox{ and } \qquad \underset{n\rightarrow\infty}{\lim}\mathbb{E}[Z_n\mid Z_n>0]=\infty.
\end{equation}
Kersting \cite[ Theorem 4]{kersting2020unifying} showed that  under condition \eqref{eq_cond_kersting}, the following asymptotics hold
\[
\mathbb{E}[Z_n|Z_n>0]\sim a_n  \qquad \mbox{ and }\qquad \mathbb{P}(Z_n>0)\sim \frac{\mu_n}{a_n}, \qquad \text{as }\  n\to \infty.
\]
So  a regular
GWVE is \emph{critical} if and only if
\begin{equation}
\label{Kcriticality}
\underset{n\rightarrow\infty}{\lim}a_n=\infty
\qquad \mbox{and}\qquad \underset{n\rightarrow\infty}{\lim}\frac{a_n}{\mu_n}=\infty.
\end{equation} 
In this case, the process becomes extinct a.s. and Yaglom's limit exists. More precisely,  Kersting \cite{kersting2020unifying} (see also Cardona-Tob\'on and Palau \cite{CardonaPalau}) also showed that that for a critical GWVE satisfying \eqref{eq_cond_kersting}  
\begin{equation*}
\left(\frac{Z_n}{a_n}; \p(\ \cdot\ | Z_n > 0)\right) \stackrel{(d)}{\longrightarrow} \mathbf{e} , \qquad \mbox{ as }\ n\rightarrow \infty,
\end{equation*}
where  $\mathbf{e}$ is a standard exponential random variable. 
The proof in \cite{kersting2020unifying} relies 
on finding upper and lower bounds for the shape function associated to $f$. Recall that for a probability generating function $f$ with  finite second moment, the shape function $g:[0,1]\rightarrow [0,\infty)$ is defined as 
\begin{equation*}\label{eq: shape}
g(s)=\frac{1}{1-f(s)}-\frac{1}{f'(1)(1-s)}, \qquad 0 \leq s< 1, \qquad g(1)=\frac{ f''(1)}{2f'(1)^2}.
\end{equation*}

We aim to study critical GWVE whose offspring distributions do not necessarily possess finite second moments, thereby going beyond the regularity framework introduced in \cite{kersting2020unifying}. Nevertheless, we adopt the notion of criticality proposed therein, as it closely parallels the classical notion of criticality in a constant environment. Within this broader framework, our main objective is to investigate the existence of a Yaglom limit.

The offspring distributions that we are interested on are close to those studied by Slack \cite{slack1968branching} in the constant environment case.
More precisely, Slack \cite{slack1968branching} considered offspring distribution whose p.g.f. satisfies
that $f'(1)=1$ and 
\[f(s)=s+(1-s)^{1+\alpha}\ell(1-s), \qquad  s\in[0,1],\]
where $\ell$ is slowly varying as $x\rightarrow 0+$ and $0<\alpha\leq 1$. The Yaglom limit obtained in \cite{slack1968branching} is as follows:  the random variables 
$(1-f_{0,n}(0))Z_n$ conditioned on $\{Z_n>0\}$ converge in distribution to a random variable $W_\alpha$ that is characterised by
\begin{equation}\label{eqW}
\mathbb{E}[e^{-\lambda W_\alpha}]=1-\left(\frac{1}{1+\lambda^{-\alpha}}\right)^{1/\alpha}, \qquad \lambda> 0.
\end{equation}

Motivated by \cite{kersting2020unifying} and \cite{slack1968branching}, we consider offspring distributions whose probability generating functions are of the form
\begin{equation}\label{eqSlack}
	f_n(s)= 1- f_n'(1)(1-s) + C_n(1-s)^{1+\alpha}\ell_n(1-s), \qquad s\in[0,1], \quad n\ge 1,
\end{equation}
where $\alpha\in(0,1]$, $C_n>0$ and $\ell_n$ is a positive function on $(0,1]$, with $\ell_n(1)=1$, that admits a finite and strictly positive limit $\ell_n(0)$ at $0^+$. 

Observe that by evaluating \eqref{eqSlack} at $s=0$, we obtain $C_n=f_n(0)-1+f_n'(1)=\mathbb{E}[(\chi^{(n)}_1-1)^+]$. Therefore, $C_n>0$ is equivalent to $\mathbb{P}(\chi^{(n)}_1\in\{0,1\})<1$. The existence of a finite and positive limit $\ell_n(0)$ is a genuine restriction for our methodology.
The latter implies the existence of the analogue of the shape function in the interval $[0,1]$. That is to say, for any $n\geq 1$ and  $\alpha\in(0,1]$, we may define the $\alpha$-shape function as 
\begin{equation}\label{shapefunction}
g_n^{(\alpha)}(s):=\frac{1}{(1-f_n(s))^\alpha}-\frac{1}{f_n'(1)^{\alpha}(1-s)^{\alpha}},\quad s\in [0,1), 
\end{equation}
and
\begin{equation}\label{eq:defg1n}
g_n^{(\alpha)}(1):=\frac{\alpha\,C_n\ell_n(0)}{f_n'(1)^{1+\alpha}}.
\end{equation}
Observe that when $\alpha=1$ we recover the shape function introduced in Kersting \cite{kersting2020unifying}, and thus $C_n\ell_n(0)=f_n''(1)/2$.

In order to state our main result, we require the following two assumptions,
\begin{equation}
\label{continuidaduniforme}
\lim_{u\rightarrow0}\sup_{n\ge 1}\left|1-\frac{\ell_n(\theta_n u)}{\ell_n(0)}\right|=0, \qquad \mbox{where} \qquad \theta_n:=\frac{1}{1+f_n'(1)},\quad n\ge1,
\end{equation}
and
\begin{equation}\label{eqCriticalACl}
\sum_{k=1}^{n}\frac{g^{(\alpha)}_{k}(1)}{\mu_{k-1}^\alpha}\longrightarrow \infty \qquad \textrm{and} \qquad \mu_n^\alpha\sum_{k=1}^{n}\frac{g^{(\alpha)}_{k}(1)}{\mu_{k-1}^\alpha}\longrightarrow \infty,\qquad  \mbox{ as } n\rightarrow \infty.
\end{equation}
 When $\alpha=1$,  condition \eqref{eqCriticalACl} is the same as  \eqref{Kcriticality}.
On the other hand, the sequence $(\theta_n^{-1},n\geq 1)$  plays the role of the factor $1+\mathbb{E}[\chi_1^{(n)}]$ in condition \eqref{eq_cond_kersting}. As we will see in Lemma \ref{lem:trunc},  when $\alpha=1$,  condition \eqref{continuidaduniforme} is equivalent to \eqref{eq_cond_kersting}. 

We now introduce the normalising sequence
\[
d_n:=\left(\mu_n^{\alpha}\sum_{k=1}^{n}\frac{g_k^{(\alpha)}(1)}{\mu_{k-1}^{\alpha}}\right)^{\frac{1}{\alpha}}, \qquad n\ge 1.
\]
Observe that $d_n=a_n$, when $\alpha=1$. We  state our main Theorem.
 
\begin{teo}[Yaglom's limit]\label{theo:Yaglomexaml}
Assume that $(Z_n,n\ge 0) $ is a  GWVE whose probability generating functions are of the form \eqref{eqSlack} that satisfy  \eqref{continuidaduniforme}. Then, the following hold.
\begin{itemize}
\item[(a)] The process is critical as in  \eqref{eqcritical}, if and only if \eqref{eqCriticalACl} holds. In this circumstance,  $\Pro{Z_n>0}\sim\mu_n/d_n$ and $\mathbb{E}[Z_n \mid Z_n>0]\sim d_n$ as $n\to\infty$. 
\item[(b)] If \eqref{eqCriticalACl} holds, then $d_n^{-1}Z_n$ under $\p(\ \cdot\ | Z_n > 0)$ converges in distribution to a random variable $W_\alpha$ whose Laplace transform is given in \eqref{eqW}, that is,
\[
\mathbb{E}\left[1-e^{-\lambda \frac{Z_n}{d_n}}\Big| Z_n>0\right]
\xrightarrow[n\to\infty]{}\left(\frac{1}{1+\lambda^{-\alpha}}\right)^{1/\alpha}, \qquad \lambda > 0.
\]
\end{itemize}
\end{teo}

Observe that in the finite variance setting, i.e. $\alpha=1$, $W_1$ is  exponentially distributed. The latter coincides with the Yaglom limit obtained by Kersting \cite{kersting2020unifying} (see also Cardona-Tobón and Palau \cite{CardonaPalau}).
In the infinite variance case, to the best of our knowledge, a Yaglom limit has been obtained only for power-fractional offspring distributions, see  Sagitov and Zhumayev \cite{SZ}. The authors in \cite{SZ} showed that for this family of random variables, in the critical regime, $Z_n$ suitably normalised and conditioned on survival converges in distribution to $W_\alpha$.

It is important to note that when $\alpha\in(0,1)$, the offspring distribution possesses a  power-law tail. Indeed, 
let $\chi$ be a random variable whose probability generating function $f$ is of the form \eqref{eqSlack} with $\alpha\in(0,1)$, where we drop the index $n$. Writing $f'(1)=\sum_{k\ge0}\mathbb P(\chi>k)$ and $1-f(s)=(1-s)\sum_{k\ge0}s^k\,\mathbb P(\chi>k)$,  by using $1-s^k=(1-s)\sum_{j<k}s^j$, Tonelli's theorem gives
\begin{equation}\label{eqCl}
C(1-s)^{\alpha-1}\ell(1-s)=\frac{f(s)-1+f'(1)(1-s)}{(1-s)^2}=\sum_{j=0}^\infty s^j\sum_{k>j}\mathbb{P}(\chi>k),\qquad s\in[0,1).
\end{equation}
The sequence $(T_j, j \ge 0)$ defined as $T_j:=\sum_{k>j}\mathbb P(\chi>k)$, is non-negative and non-increasing, then Karamata's Tauberian theorem \cite[Corollary 1.7.3 ]{BGT} implies that $T_j\sim C\Gamma(1-\alpha)^{-1}j^{-\alpha}\ell(1/j)$ as $j\to \infty$. Since $k\mapsto\mathbb P(\chi>k)$ is non-increasing, the Monotone Density Theorem \cite[Theorem 1.7.2]{BGT} gives $\mathbb P(\chi>k)\sim\alpha C\Gamma(1-\alpha)^{-1}k^{-(1+\alpha)}\ell(1/k)$ as $k\to \infty$. Therefore, $\ell$ admits a limit $\ell(0)\in(0,\infty)$ at $0^+$ if and only if $\mathbb{P}(\chi>k)\sim c\,k^{-(1+\alpha)}$ as $k\to\infty$ for some $c\in(0,\infty)$, in which case
$c=\alpha\, C \Gamma(1-\alpha)^{-1} \ell(0).$

Thus, the family \eqref{eqSlack} consists of offspring distributions with a pure power-law tail of index $1+\alpha$. 
In particular, in a constant critical environment, Theorem \ref{theo:Yaglomexaml} recovers the result of Slack \cite{slack1968branching} in the case where his slowly varying function has a finite and positive limit at $0$. 
The case of general slowly varying functions is left open.

There is a way to express assumption \eqref{continuidaduniforme} in terms of the offspring distribution. In order to keep  this manuscript in a reasonable size, we decide to omit this result, for interested readers we refer to the Appendix of {our arxiv version}.

The remainder of the paper is organised as follows. Section \ref{sec:examples} is devoted to illustrating our main results through some examples. 
Section \ref{sec:proofs} contains the proof of Theorem \ref{theo:Yaglomexaml}.

\section{Examples}\label{sec:examples}
In this section we illustrate Theorem \ref{theo:Yaglomexaml}. 
We first explain how the setting in \cite{kersting2020unifying} fits into our framework. We then consider three families of offspring distributions: the power-fractional family; environments with a common function $\ell$; and a mixture of heavy-tailed distribution with Poisson distributions. In each case, we identify conditions under which assumption \eqref{continuidaduniforme} and the criticality conditions \eqref{eqCriticalACl} are satisfied.
 Finally, we provide an example where without assumption \eqref{continuidaduniforme},  condition \eqref{eqCriticalACl} does not imply that the process is critical, by showing that it survives with positive probability.

\subsection{Finite second moments}\label{sec:finitevar}
Let $\alpha=1$ and let $\chi$ be a random variable whose probability generating function $f$ satisfies \eqref{eqSlack}. In this case, $C=f'(1)-1+f(0)$ and by simplifying  \eqref{eqCl}, we have 
\begin{equation}\label{eq:ellalpha1}
C\ell(1-s)=\frac{f(s)-1+f'(1)(1-s)}{(1-s)^2}=\sum_{j=0}^{\infty}\mathbb{E}\big[(\chi-j-1)^+\big]s^j,\qquad s\in[0,1).
\end{equation}
In particular, $\ell$ is non-increasing on $(0,1]$ and
 $C\ell(0)=f''(1)/2$. Hence, $\ell$ has a finite limit at $0$ if and only if $\chi$ has a finite second moment. In this case,  using that $\ell(1)=1$, we get
\[
\ell(0)=\frac{f''(1)}{2(f'(1)-1+f(0))}\ge 1\qquad\mbox{and}\qquad g^{(1)}(1)=\frac{f''(1)}{2f'(1)^2}=g(1).
\]
Consequently, for a varying environment $(f_1,f_2,\ldots)$ with finite second moments, conditions \eqref{Kcriticality} and  \eqref{eqCriticalACl} coincide. Additionally, $d_n=a_n$ for all $n$. 
The next lemma shows that conditions \eqref{eq_cond_kersting} and \eqref{continuidaduniforme} are the same.

\begin{lemma}\label{lem:trunc}
Let $\alpha=1$, let $(f_1,f_2,\ldots)$ be probability generating functions of the form \eqref{eqSlack} with finite second moments, and let $(\theta_n,n\ge1)$ be any sequence in $(0,1]$. Denote by $\chi^{(n)}$ a random variable with p.g.f. given by $f_n$. Then, the following are equivalent:
\begin{itemize}
\item[(i)] $\displaystyle \lim_{u\downarrow0}\sup_{n\ge1}\left(1-\frac{\ell_n(\theta_n u)}{\ell_n(0)}\right)=0$;
\item[(ii)] for every $\varepsilon>0$ there exists a finite constant $c_\varepsilon>0$ such that, for all $n\ge1$,
\[
\mathbb{E}\left[\left(\chi^{(n)}\right)^2\mathbf{1}_{\{\chi^{(n)}>c_\varepsilon/\theta_n\}}\right]\leq \varepsilon\, \mathbb{E}\left[\left(\chi^{(n)}\right)^2\mathbf{1}_{\{\chi^{(n)}\geq 2\}}\right].
\]
\end{itemize}
In particular, by taking $\theta_n=(1+f_n'(1))^{-1}$, assumption \eqref{continuidaduniforme} is equivalent to condition \eqref{eq_cond_kersting}.
\end{lemma}

\begin{proof} 
Before we prove the equivalences, we first deduce two inequalities that will be useful for our purposes.
Let   \[S_i^{(n)}:=\sum_{j=i}^{\infty}\mathbb{E}[(\chi^{(n)}-j-1)^+]=\frac{1}{2}\mathbb{E}\big[(\chi^{(n)}-i)(\chi^{(n)}-i-1)\mathbf{1}_{\{\chi^{(n)}\geq i+2\}}\big], \qquad n\geq 1, i\geq 0,\]
where we have used that 
\[\sum_{j=i}^{\infty}(x-j-1)^+=[(x-i-1)+(x-i-2)+\cdots+1]\mathbf{1}_{\{x\geq i+2\}}= \frac{1}{2}(x-i)(x-i-1)\mathbf{1}_{\{x\geq i+2\}}.\]
By letting $s\uparrow1$ in \eqref{eq:ellalpha1} (monotone convergence), we obtain $C_n\ell_n(0)=S_0^{(n)}$. Moreover,
\begin{equation}\label{eqS01}
2S_0^{(n)}=\mathbb{E}\big[\chi^{(n)}(\chi^{(n)}-1)\mathbf{1}_{\{\chi^{(n)}\geq2\}}\big]\leq \mathbb{E}\big[(\chi^{(n)})^2\mathbf{1}_{\{\chi^{(n)}\geq2\}}\big]
\end{equation}
and 
\begin{equation}\label{eqS02}
\mathbb{E}\big[(\chi^{(n)})^2\mathbf{1}_{\{\chi^{(n)}\geq2\}}\big]
=
\mathbb{E}\big[\chi^{(n)}(\chi^{(n)}-1)\mathbf{1}_{\{\chi^{(n)}\geq2\}}\big]+\mathbb{E}\big[\chi^{(n)}\mathbf{1}_{\{\chi^{(n)}\geq2\}}\big]\leq 
4 S_0^{(n)}.
\end{equation}

\textit{$(i)\Rightarrow (ii)$.} Let $\varepsilon>0$ and choose $u\in(0,1]$,  such that  $1-\ell_n(\theta_n u)/\ell_n(0)\le\varepsilon/8$, for every $n\geq 1$.  We also let $J_n:=\lceil 1/(\theta_n u)\rceil$, $n\geq 1$.
Observe that   $(1-\theta_n  u)^j\le e^{-\theta_n u j}\le e^{-1}$, for every $j\ge J_n$.   Hence,  \eqref{eq:ellalpha1} and the fact that  $C_n\ell_n(0)=S_0^{(n)}$ imply that 
\begin{equation}
\begin{split}\label{eq:asump1}
\frac{\varepsilon}{8} \geq 1-\frac{\ell_n(\theta_n u)}{\ell_n(0)} &=  \frac{1}{S_0^{(n)}} \sum_{j=0}^{\infty} \mathbb{E}[(\chi^{(n)}-j-1)^+](1-(1-\theta_n u)^j) \geq  (1-e^{-1})  \frac{S_{J_n}^{(n)}}{S_0^{(n)}},
\end{split}
\end{equation}
for every for $n\geq 1$. On the event $\{\chi^{(n)}\geq 2J_n+2\}$, we have that $\chi^{(n)}-J_n-1\geq \chi^{(n)}/2$, implying $(\chi^{(n)}-J_n)(\chi^{(n)}-J_n-1)\geq (\chi^{(n)})^2/4$. Then,
\[
\mathbb{E}\left[\left(\chi^{(n)}\right)^2\mathbf{1}_{\{\chi^{(n)}>2J_n +2\}}\right]\leq 4 \mathbb{E}\left[(\chi^{(n)}-J_n)(\chi^{(n)}-J_n -1)\mathbf{1}_{\{\chi^{(n)}\geq J_n +2\}}\right]=8S_{J_n}^{(n)}.
\]

Therefore, by taking  $c_\varepsilon:=2/u+4$ together with previous inequality, \eqref{eq:asump1}, and  \eqref{eqS01}, we obtain 
\[
\mathbb{E}\left[\left(\chi^{(n)}\right)^2\mathbf{1}_{\{\chi^{(n)}>c_\varepsilon/\theta_n\}}\right]\leq \mathbb{E}\left[\left(\chi^{(n)}\right)^2\mathbf{1}_{\{\chi^{(n)}>2J_n +2\}}\right]
\leq  \frac{\varepsilon\mathbb{E}\big[(\chi^{(n)})^2\mathbf{1}_{\{\chi^{(n)}\geq2\}}\big]}{2(1-e^{-1})},
\]
which implies (ii) by noticing that $2(1-e^{-1})>1$.

\textit{$(ii)\Rightarrow (i)$.} Let $\varepsilon>0$, $c_\varepsilon$ be as in the statement, and set $J_n:=\lceil c_\varepsilon/\theta_n\rceil$. Observe that 
for $j<J_n$ and $u\in(0,1]$, we have  $1-(1-\theta_n u )^j\le j \theta_n u\le (c_\varepsilon+1)u$. Therefore, 
\begin{equation*}
\begin{split}
1-\frac{\ell_n(\theta_n u)}{\ell_n(0)} &=  \frac{1}{S_0^{(n)}} \sum_{j=0}^{\infty} \mathbb{E}[(\chi^{(n)}-j-1)^+](1-(1-\theta_n u)^j)\\
&\leq  \frac{(c_\varepsilon+1)u}{S_0^{(n)}} \sum_{j=0}^{J_n-1} \mathbb{E}[(\chi_1^{(n)}-j-1)^+] +  \frac{1}{S_0^{(n)}}\sum_{j=J_n}^{\infty} \mathbb{E}[(\chi_1^{(n)}-j-1)^+]. 
\end{split}
\end{equation*}
Then, we have proved
\[1-\frac{\ell_n(\theta_n u)}{\ell_n(0)}\leq (c_\varepsilon+1)u +  \frac{S_{J_n}^{(n)}}{S_0^{(n)}}.\]
In order to conclude, we show that  $S_{J_n}^{(n)}/S_0^{(n)}\leq 2\varepsilon$. Indeed, 
\[
\begin{split}
S_{J_n}^{(n)}
&\leq   \frac{1}{2}\,\mathbb{E}\left[\left(\chi_{1}^{(n)}\right)^2\mathbf{1}_{\{\chi_{1}^{(n)}>J_n\}}\right]  \\
&\hspace{2cm}\le \frac{1}{2}\,\mathbb{E}\left[\left(\chi_{1}^{(n)}\right)^2\mathbf{1}_{\{\chi_{1}^{(n)}>c_\varepsilon/ \theta_n\}}\right] \le  \frac{\varepsilon}{2}\, \mathbb{E}\left[\left(\chi_{1}^{(n)}\right)^2\mathbf{1}_{\{\chi_{1}^{(n)}\ge 2\}}\right]\leq 2 \varepsilon S_0^{(n)},
\end{split}
\]
where the first inequality follows from the definition of $S_i^{(n)}$, the second from the definition of $J_n$, the third from our assumption, and the last is precisely \eqref{eqS02}. Hence \[\sup_{n\ge1}\big(1-\ell_n(\theta_n u)/\ell_n(0)\big)\le (c_\varepsilon+1)u+2\varepsilon,\] for every $u\in(0,1]$; letting first $u\downarrow0$ and then $\varepsilon\downarrow0$ gives (i).
	\end{proof}

\subsection{Power-fractional}\label{sec:pf}
Power-fractional distributions were studied  by Sagitov and Lindo \cite{lindosag}, under the name of theta-branching processes, as a generalisation of linear-fractional distributions (the name power-fractional is due to Alsmeyer and Hoang \cite{AlsmeyerHoang}). We say that a random variable $X$ follows a power-fractional distribution with parameter $\alpha\in(0,1)$ if it has finite mean $f'(1)>0$; there exists a constant $b>0$ with $f'(1)^{-\alpha}+b\geq 1$; and  its probability generating function is given by
\[
f(s)=1-\left[\frac{1}{f'(1)^\alpha(1-s)^\alpha}+b\right]^{-1/\alpha}, \qquad s\in [0,1), \qquad \mbox{and}  \qquad f(1)=1.
\]
The constraint $f'(1)^{-\alpha}+b\ge1$ is equivalent to $f(0)\ge0$, and it is necessary and sufficient for $f$ to be a probability generating function; see \cite{lindosag}. 
Observe that the power-fractional distributions are those whose $\alpha$-shape functions \eqref{shapefunction} are constant, $g^{(\alpha)}\equiv b$.
Such a generating function is of the form \eqref{eqSlack}, with
\begin{equation}\label{eq:lpower}
C=f'(1)\Big[1-\big(1+bf'(1)^{\alpha}\big)^{-1/\alpha}\Big]\quad\mbox{and}\quad
\ell(x)=\frac{1}{x^\alpha}\,\frac{1- \left[1 + bf'(1)^{\alpha}x^\alpha\right]^{-1/\alpha}}{1- \left[1 + bf'(1)^{\alpha}\right]^{-1/\alpha}},\   x\in (0,1].
\end{equation}
Since 
\[(1+y)^{-1/\alpha}=1-y/\alpha+O(y^2), \qquad \mbox{as }y\downarrow0,\]
 the function $\ell$ has a finite and strictly positive limit at zero, namely
\[
\ell(0)=\frac{bf'(1)^\alpha}{\alpha\big[1-(1+bf'(1)^\alpha)^{-1/\alpha}\big]}.
\]

Consider now a GWVE whose environment is power-fractional, with parameters $f_n'(1)$ and $b_n$. By \eqref{eq:lpower} and the expression of $\ell_n(0)$,
\[
\frac{\ell_n(x)}{\ell_n(0)}=\phi\big(b_nf_n'(1)^{\alpha}x^{\alpha}\big),\quad x\in(0,1],\qquad\mbox{where}\quad \phi(y):=\frac{\alpha\big(1-(1+y)^{-1/\alpha}\big)}{y},\quad y>0.
\]
The function $\phi$ is continuous and decreasing on $(0,\infty)$, with $\phi(0+)=1$ and $\phi(y)\to0$ as $y\to\infty$. Therefore, for every $u\in(0,1]$,
\[
\sup_{n\ge1}\left|1-\frac{\ell_n(\theta_n u)}{\ell_n(0)}\right|=1-\phi\big(R^*u^{\alpha}\big),\qquad\mbox{where}\qquad R^*:=\sup_{n\ge1}b_n\left(\frac{f_n'(1)}{1+f_n'(1)}\right)^{\alpha}\in(0,\infty],
\]
with the convention $\phi(\infty)=0$. We conclude that assumption \eqref{continuidaduniforme} holds if and only if $R^*<\infty$. In particular, it holds whenever the sequence $(b_n,n\ge1)$ is bounded. 
Since $g_k^{(\alpha)}(1)=b_k$, the criticality conditions \eqref{eqCriticalACl} read
\begin{equation*}
\sum_{k=1}^{n}\frac{b_k}{\mu_{k-1}^\alpha}\longrightarrow \infty \qquad \textrm{and} \qquad \mu_n^\alpha\sum_{k=1}^{n}\frac{b_k}{\mu_{k-1}^\alpha}\longrightarrow \infty, \quad \text{as } \ n\to \infty
\end{equation*}
and the normalising sequence is $d_n=\mu_n\big(\sum_{k=1}^{n}b_k\mu_{k-1}^{-\alpha}\big)^{1/\alpha}$.
Under these conditions, the Yaglom limit holds: namely,
$Z_n/d_n$, conditioned on $\{ Z_n>0\}$, converges in distribution to the r.v. $W_\alpha$ whose distribution is characterised by  \eqref{eqW}.

In fact, for power-fractional environments, assumption \eqref{continuidaduniforme} is not needed. Indeed, since $g_k^{(\alpha)}\equiv b_k$ for every $k\ge1$, Lemma \ref{Lemmag0n} below, shows that $f_{0,n}$ is again power-fractional, with mean $\mu_n$ and parameter $b_{0,n}=\sum_{k=1}^{n}b_k\mu_{k-1}^{-\alpha}$ (see also \cite[Lemma 3.1]{AlsmeyerHoang}). Consequently, $d_n=\mu_n b_{0,n}^{1/\alpha}$ and
\[
\mathbb{E}\left[1-e^{-\lambda Z_n/d_n}\,\big|\, Z_n>0\right]=\frac{1-f_{0,n} (e^{-\lambda/d_n})}{1-f_{0,n}(0)}=\left(\frac{1+d_n^{-\alpha}}{1+(d_n(1-e^{-\lambda/d_n}))^{-\alpha}}\right)^{1/\alpha},
\]
which converges to $(1+\lambda^{-\alpha})^{-1/\alpha}$ as soon as $d_n\to\infty$.

\subsection{A common function $\ell$}\label{sec:commonell}
Suppose that there exists a function $\ell$ such that $\ell_n=\ell$ for every $n\ge1$, with $\ell(1)=1$ and $\ell(0)\in(0,\infty)$.  In this setting, assumption  \eqref{continuidaduniforme} is automatically satisfied. Since $g_k^{(\alpha)}(1)\mu_{k-1}^{-\alpha}=\alpha\ell(0)C_k/(f_k'(1)\mu_k^\alpha)$, the criticality conditions \eqref{eqCriticalACl} are equivalent to
\begin{equation}\label{eq:criticalconstantell}
\sum_{k=1}^{n}\frac{C_k}{f_k'(1)\mu_{k}^\alpha}\longrightarrow \infty \qquad \mbox{ and } \qquad \mu_n^\alpha\sum_{k=1}^{n}\frac{C_k}{f_k'(1)\mu_{k}^\alpha}\longrightarrow \infty,\qquad  \mbox{ as } n\longrightarrow \infty.
\end{equation}

We next provide an explicit example illustrating how these conditions can be satisfied in the particular case $\ell\equiv 1$. To this end, we construct a sequence of probability generating functions whose associated parameters satisfy \eqref{eq:criticalconstantell}.
Fix $\alpha\in(0,1)$ and consider the functions
\[f_n(s):=1-  f'_n(1)(1-s) + C_n(1-s)^{1+\alpha}, \quad \qquad n\ge 1, \quad s\in[0,1].\]
 For $C_n>0$, such a function is a probability generating function, with mean $f_n'(1)$, if and only if
\begin{equation}\label{conditionsAC}
0< (1+\alpha)C_n\leq f'_n(1)\leq 1+C_n.
\end{equation}
Indeed, since $f_n(1)=1$, it is equivalent to check that the Taylor coefficients $f^{(k)}_n(0)/k!$ are non-negative. The last is easily checked by noting that  $f_n(0) = 1- f'_n(1)+ C_n$, $f'_n(0)= f'_n(1)- (1+\alpha)C_n$, $f^{(2)}_n(0) =C_n(1+\alpha)\alpha$ and $f^{(k)}_n(0) =C_n(1+\alpha)\alpha\prod_{j=1}^{k-2}(j-\alpha)$, for $k\ge3$.

 Now let
\[
f'_n(1)= 1+ \frac{1}{n}\qquad \text{and}\qquad C_n = \frac{f'_n(1)}{1+\alpha} - \epsilon, \qquad n\ge 1,\qquad\mbox{where}\quad 0<\epsilon < \frac{1-\alpha}{1+\alpha}.
\]
Then
\begin{equation}\label{eq:boundCA}
	\frac{C_n}{f'_n(1)}=\frac{1}{1+\alpha}-\frac{\epsilon n}{1+n}\in\left[\frac{\alpha}{1+\alpha}, \frac{1}{1+\alpha}\right], \qquad n\geq 1,
\end{equation}
and $1+C_n-f'_n(1)=1-\alpha f'_n(1)/(1+\alpha)-\epsilon\ge0$, because $f'_n(1)\le2$. Hence \eqref{conditionsAC} holds for every $n\ge1$. Consequently, $f_n(s):=1-f'_n(1)(1-s)+C_n(1-s)^{1+\alpha}$ defines a varying environment with means $f_n'(1)$ and $\mu_n=\prod_{j=1}^n(1+1/j)=n+1$. By \eqref{eq:boundCA}, the following inequalities
\[
\frac{\alpha}{1+\alpha}\sum_{k=1}^{n}\frac{1}{(k+1)^{\alpha}}\leq \sum_{k=1}^{n}\frac{C_k}{f_k'(1)\mu_k^\alpha}\leq\frac{1}{1+\alpha} \sum_{k=1}^{n}\frac{1}{(k+1)^{\alpha}},
\]
and an integral test, both conditions in \eqref{eq:criticalconstantell} hold and Theorem \ref{theo:Yaglomexaml} applies. Note that, in this example, the mean $\mu_n=n+1$ tends to infinity although the process is critical. Moreover, since $C_k/f'_k(1)\to(1+\alpha)^{-1}-\epsilon$, we have $d_n\sim \kappa^{1/\alpha} n^{1/\alpha}$ and $\Pro{Z_n>0}\sim \kappa^{-1/\alpha}n^{(\alpha-1)/\alpha}$ as $n\rightarrow\infty$, where $\kappa:=\frac{\alpha}{1-\alpha}\big(\frac{1}{1+\alpha}-\epsilon\big)$.

\subsection{Poisson compounds of a heavy-tailed distribution}\label{sec:poisson}
In this example the family of environments have infinite-variance offspring distributions and their means may be unbounded. 
Let $\alpha\in(0,1)$ and $(\lambda_n,n\ge1)$ be a sequence of positive numbers.
Let $\chi$ be a random variable with a power-law tail of parameter $\alpha$ whose probability generating function 
$F$ has the form \eqref{eqSlack}, with mean $F'(1)$, constant $C_F>0$ and function $\ell$. 
For each generation $n$, the offspring distribution is given by the random sum of $\chi$ independent Poisson random variables with parameter $\lambda_n$; then its  probability generating function is given by $f_n(s)=F\big(e^{-\lambda_n(1-s)}\big), s\in[0,1] $.
Observe that  $f_n'(1)=F'(1)\lambda_n$ and
\begin{align*}
f_n(s)&=1- F'(1)(1-e^{-\lambda_n(1-s)}) + C_F(1-e^{-\lambda_n(1-s)})^{1+\alpha}\ell(1-e^{-\lambda_n(1-s)})\\
&=1- F'(1)\lambda_n(1-s)+ (1-s)^{1+\alpha}C_n\ell_n(1-s),
\end{align*}
where, for  $u\in(0,1]$,
\begin{equation}\label{eqPoissonCl}
C_n\ell_n(u)=C_F\left(\frac{1-e^{-\lambda_n u}}{u}\right)^{1+\alpha}\ell(1-e^{-\lambda_n u})-\frac{F'(1)(1-e^{-\lambda_nu}-\lambda_n u)}{u^{1+\alpha}}.
\end{equation}
By taking $u\rightarrow 0$, we obtain $C_n\ell_n(0)=C_F\lambda_n^{1+\alpha}\ell(0).$ Then, for every $u\in(0,1]$ and $n\geq 1$
\[
\left|1-\frac{\ell_n(\theta_n u )}{\ell_n(0)}\right|=\left|1-\left(\frac{1-e^{-\lambda_n \theta_n u}}{\lambda_n\theta_n u}\right)^{1+\alpha}\frac{\ell(1-e^{-\lambda_n\theta_n u})}{\ell(0)}-\frac{F'(1)(1-e^{-\lambda_n\theta_n u}-\lambda_n \theta_nu)}{C_F\ell(0)(\lambda_n\theta_n u)^{1+\alpha}}
\right|
\]
Since  $\theta_n=(1+\lambda_nF'(1))^{-1}$ and   $\lambda_n\theta_n=\lambda_n/(1+\lambda_nF'(1))\leq 1/F'(1)$ , we can bound
\[
\sup_{n\ge 1}\left|1-\frac{\ell_n(\theta_n u)}{\ell_n(0)}\right|\leq \sup_{v\in[0,u/F'(1)]}\left|1-\left(\frac{1-e^{-v}}{v}\right)^{1+\alpha}\frac{\ell(1-e^{-v})}{\ell(0)}-\frac{F'(1)(1-e^{-v}-v)}{C_F\ell(0)v^{1+\alpha}}
\right|.
\]
The latter inequality implies that the left-hand side  tends to zero as $u$ goes to zero. Therefore, assumption \eqref{continuidaduniforme} holds. 
Moreover, by \eqref{eq:defg1n},
\[
g_n^{(\alpha)}(1)=\frac{\alpha\, C_n\ell_n(0)}{f_n'(1)^{1+\alpha}}=\frac{\alpha\, C_F\ell(0)}{F'(1)^{1+\alpha}}=g_F^{(\alpha)}(1),\qquad n\ge1,
\]
where $g_F^{(\alpha)}$ denotes the $\alpha$-shape function of $F$. Consequently, the criticality conditions \eqref{eqCriticalACl} read
\[
\sum_{k=1}^{n}\frac{1}{\mu_{k-1}^\alpha}\longrightarrow \infty \quad  \textrm{and} \quad \mu_n^\alpha\sum_{k=1}^{n}\frac{1}{\mu_{k-1}^\alpha}\longrightarrow \infty, \quad n \to \infty\ \quad\mbox{with}\quad \mu_n=F'(1)^n\lambda_1\cdots\lambda_n,
\]
and, under these conditions, Theorem \ref{theo:Yaglomexaml} applies with $d_n=\mu_n\big(g_F^{(\alpha)}(1)\sum_{k=1}^n\mu_{k-1}^{-\alpha}\big)^{1/\alpha}$.

 For instance, this is the case when $F'(1)=1$, $\lambda_{2j-1}=j$ and $\lambda_{2j}=1/j$ for $j\ge1$. Note that  the offspring means are unbounded $f_n'(1)=\lambda_n$ are unbounded, and so are the expected population sizes, since $\mu_{2j-1}=j$ and $\mu_{2j}=1$.

\subsection{Counterexample: Criticality fails}
Now we exhibit an example where  \eqref{continuidaduniforme} does not hold, condition \eqref{eqCriticalACl} holds and  the process survives with positive probability. In other words, without assumption \eqref{continuidaduniforme}, condition \eqref{eqCriticalACl} does not imply criticality.

Let $\alpha\in(0,1)$ and $\beta>1/\alpha$. By example \ref{sec:commonell}, $F$ defined as  \[F(s):=s+(1-s)^{1+\alpha}/(1+\alpha), \qquad s\in[0,1],\] 
is a probability generating function that satisfies \eqref{eqSlack} with $\ell\equiv 1$, $F'(1)=1$ and $C=(1+\alpha)^{-1}$. For any $n\geq 1$, define $\lambda_n:=n^{\beta}$ and
\[\tilde{f}_n(s):=F\big(e^{-\lambda_n(1-s)}\big)\qquad s\in[0,1].\]
By Example \ref{sec:poisson}, $\tilde{f}_n$ is a p.g.f. that satisfies \eqref{eqSlack} with mean $\tilde{f}_n'(1)=\lambda_nF'(1)$ and $\tilde{C}_n\tilde{\ell}_n$ as in \eqref{eqPoissonCl}. Let  $\varepsilon_n:=\lambda_n^{-\alpha}/2$ and define the generating function 
\begin{equation}\label{eqffail}
f_n(s):=\varepsilon_n\left(1-\frac{1}{\lambda_n}\right)+
(1-\varepsilon_n)\,s+\frac{\varepsilon_n}{\lambda_n}\,\tilde{f}_n(s),\qquad s\in[0,1].
\end{equation}
That is, each individual in generation $n$ independently of all others tosses two independent coins, with success probabilities $\varepsilon_n$ and $1/\lambda_n$, respectively. If the first coin fails, the individual has exactly one child. If the first coin succeeds and the second fails, it has no children. If both succeed, its number of children is distributed according to $\tilde{f}_n$. Observe that the function $f_n$ can be rewritten as 
\[f_n(s)= 1-(1-s)+(1-s)^{1+\alpha}\frac{\varepsilon_n}{\lambda_n}\tilde C_n\tilde\ell_n(1-s),
\]
where $f_n'(1)=1$, so that $C_n\ell_n=\varepsilon_n\lambda_n^{-1}\tilde C_n\tilde\ell_n$, and $\tilde C_n\tilde\ell_n$ satisfies
\begin{equation*}
\tilde C_n\tilde\ell_n(u)=\frac{1}{1+\alpha}\left(\frac{1-e^{-\lambda_n u}}{u}\right)^{1+\alpha}-\frac{(1-e^{-\lambda_nu}-\lambda_n u)}{u^{1+\alpha}}
, \qquad u\in(0,1].
\end{equation*}
By taking $u\rightarrow 0$, we obtain $\tilde C_n\tilde\ell_n(0)=(1+\alpha)^{-1}\lambda_n^{1+\alpha}$, hence \[C_n\ell_n(0)=\varepsilon_n\lambda_n^{-1}(1+\alpha)^{-1}\lambda_n^{1+\alpha}=\frac{1}{2(1+\alpha)}.\] Since  $\theta_n=(1+f_n'(1))^{-1}=1/2$ and   $\lambda_n\theta_n=n^{\beta}/2$, we have that for every $u\geq 0$ and $n\geq 1$
\[
\left|1-\frac{\ell_n(\theta_n u)}{\ell_n(0)}\right|=
\left|1-\left(\frac{1-e^{- un^{\beta}/2}}{ un^{\beta}/2}\right)^{1+\alpha} + \frac{(1+\alpha)(1-e^{-u n^{\beta}/2}-un^{\beta}/2)}{( u n^{\beta}/2)^{1+\alpha}}
\right|.
\]
Note that for every $n\geq 1$, the previous function converges to zero as $u\rightarrow 0$ but this convergence is not uniform in $n$: as a function of $v=un^{\beta}/2$, the right-hand side tends to $1$ as $v\to\infty$, so the supremum over $n$ is close to $1$ for every $u>0$. Therefore, assumption  \eqref{continuidaduniforme} fails. On the other hand, 
by equation \eqref{eq:defg1n},
\[
g_n^{(\alpha)}(1)=\frac{\alpha\,C_n\ell_n(0)}{f_n'(1)^{1+\alpha}}=\frac{\alpha}{2(1+\alpha)},\qquad n\ge1.
\]
 Consequently, the criticality conditions \eqref{eqCriticalACl} read
\[
\sum_{k=1}^{n}\frac{\alpha}{2(1+\alpha)}=\frac{\alpha\, n}{2(1+\alpha)}
\longrightarrow \infty, \quad n \to \infty
\]
which is always satisfied. 

Finally, we also note that  $\mathbb{P}(Z_n>0)\ge\prod_{k=1}^{\infty}(1-\varepsilon_k)>0$ for any $n\geq 1$. Indeed, the  claim follows from the fact that 
 $\tilde{f}_n(s)\leq1$ and 
by \eqref{eqffail}, we deduce $1-f_n(s)\geq (1-\varepsilon_n)(1-s)$.  By a  recursive argument, we get  
\[
\mathbb{P}(Z_n>0)=1-f_{0,n}(0) = 1- f_1(f_{1,n}(0))\geq(1-\varepsilon_1)(1-f_{1,n}(0))\geq \cdots\geq \prod_{k=1}^{n}(1-\varepsilon_k).
\]
Since $\varepsilon_k=\tfrac12 k^{-\alpha\beta}\le\tfrac12$ and $\alpha\beta>1$, we have $\sum_{k\ge1}\varepsilon_k=\tfrac12\sum_{k\ge1}k^{-\alpha\beta}<\infty$. Hence the infinite product converges to a positive limit.  Therefore,  the process is not critical.

\section{Proof of Theorem \ref{theo:Yaglomexaml}}\label{sec:proofs}
Consider a sequence of offspring distributions whose probability generating functions satisfy \eqref{eqSlack}. 
The central ingredient in our approach is to analyse the $\alpha$-shape functions  defined in  \eqref{shapefunction}. Observe that for any $n\geq 1$, it can be written as 
\begin{equation}\label{eq:defg_n}
g^{(\alpha)}_n(s)
=
\frac{C_n}{f_n'(1)^{1+\alpha}}\ell_n(1-s)\,
h\bigl(x_n(s)\bigr), \qquad s\in[0,1),
\end{equation}
where 
\begin{equation}\label{defxf}
x_n(s):=
\frac{C_n}{f_n'(1)}(1-s)^\alpha\ell_n(1-s), \qquad s\in[0,1),
\end{equation}
and  $h:[0,1)\to[\alpha,\infty)$ is the continuous and increasing function defined as 
\begin{equation*}
h(0):=\alpha \qquad \mbox{and} \qquad h(x):=
\frac{1-(1-x)^\alpha}{x(1-x)^\alpha},
\qquad x>0.
\end{equation*}
In Lemma \ref{lemmax} below, we show  that for every $n\geq 1$, the mapping $s\mapsto x_n(s)$ is non-increasing on $[0,1)$, satisfies $x_n(0)<1$, and  converges to $0$ as $s\uparrow1$. Setting $x_n(1):=0$, it follows that  $h(x_n(s))$ is well defined for all $s\in[0,1]$ and $n\geq 1$. Since $h(x_n(1))=\alpha$ for all $n\geq 1$, the existence and finiteness of  $g^{(\alpha)}_n(1-):=\lim_{s\uparrow 1}g^{(\alpha)}_n(s)$ naturally requires  $\ell_n$ to admit a finite, strictly positive limit $\ell_n$ at $0^+$. Representation \eqref{eq:defg_n} will be particularly useful in what follows, as it separates the contribution of the functions $\ell_n$ from that of the auxiliary function $h$. This will allow us to derive suitable bounds on the $\alpha$-shape functions, playing a role analogous to those obtained for the classical shape function in the finite-variance setting, see \cite[Lemmas 1 and 2]{kersting2020unifying}.

According to Lemma \ref{Lemmag0n} below, the $\alpha$-shape function associated with $f_{0,n}$ is given by
\[
g^{(\alpha)}_{0,n}(s)=\sum_{k=1}^n\frac{g^{(\alpha)}_{k}(f_{k,n}(s))}{\mu_{k-1}^\alpha}, \qquad 0\le s< 1,
\]
where $f_{k,n}(s):= f_{k+1} \circ \cdots \circ f_{n}(s)$ for $k<n$, and $f_{n,n}(s):=s$. Letting $s\uparrow1$, we see that $g^{(\alpha)}_{0,n}$ extends continuously to $s=1$, with value
\[
g^{(\alpha)}_{0,n}(1)=\sum_{k=1}^{n}\frac{g^{(\alpha)}_{k}(1)}{\mu_{k-1}^\alpha}\in(0,\infty),
\]
which is the sum appearing in \eqref{eqCriticalACl}.
Note that  $\Pro{Z_n>0}=1-f_{0,n}(0)$ and by Lemma \ref{Lemmag0n}
\begin{equation}\label{eq:survexact}
\begin{split}
\Pro{Z_n>0}=\left(\frac{1}{\mu_n^\alpha}+ g^{(\alpha)}_{0,n}(0)\right)^{-1/\alpha}\quad \mbox{and} \quad 
\mathbb{E}[Z_n\mid Z_n>0]=\left(1+ \mu_n^\alpha g^{(\alpha)}_{0,n}(0)\right)^{1/\alpha}.
\end{split}
\end{equation}
Then, the proof of Theorem \ref{theo:Yaglomexaml} consists in comparing $g^{(\alpha)}_{0,n}(s)$ with the constants $g^{(\alpha)}_{0,n}(1)$ and $g^{(\alpha)}_{0,n}(0)$. We will do it in different lemmas.  
Let us start with the description the $\alpha$-shape function associated with $f_{m,n}$.

\begin{lemma}\label{Lemmag0n}
For any $0\leq m<n$, 
\[
f_{m,n}(s)=1-\left(\frac{\mu_m^{\alpha}}{\mu_n^{\alpha}(1-s)^\alpha}+g^{(\alpha)}_{m,n}(s)\right)^{-1/\alpha}, \qquad s\in[0,1),
\] 
where $\mu_0=1$, $\mu_n=\prod_{i=1}^n f'_i(1)$, and its associated  $\alpha$-shape function satisfies 
\[
g^{(\alpha)}_{m,n}(s)= \mu_{m}^{\alpha}\sum_{k=m+1}^n\frac{g^{(\alpha)}_{k}(f_{k,n}(s))}{\mu_{k-1}^{\alpha}}, \qquad 0\le s< 1.
\]
Moreover, if $\ell_k(0)\in(0,\infty)$ for every $m<k\le n$, the last identity also holds for $s=1$, by continuity.
\end{lemma}

\begin{proof}
By relabelling the indices and using the identity $f'_{m+1}(1)\cdots f'_n(1)=\mu_n/\mu_m$, we may assume, without loss of generality, that $m=0$. We prove the desired identity by induction on $n$. By the definition of the $\alpha$-shape function, for any $i\geq1$,
\[
f_i(s)=1-\left(\frac{1}{f_i'(1)^{\alpha}(1-s)^\alpha}+g^{(\alpha)}_i(s)\right)^{-1/\alpha}, \qquad s\in[0,1).
\] 
The case $n=1$ is the definition of $g_1^{(\alpha)}$. For the case $n=2$, applying this representation twice yields
 \[
 \begin{split}
 f_1\circ f_2(s)&=1-\left(\frac{1}{f_1'(1)^{\alpha}(1-f_2(s))^\alpha}+g^{(\alpha)}_1(f_2(s))\right)^{-1/\alpha}\\
 &=1-\left(\frac{1}{f_1'(1)^{\alpha}f_2'(1)^{\alpha}(1-s)^\alpha}+\frac{g_2^{(\alpha)}(s)}{f_1'(1)^{\alpha}}+g_1^{(\alpha)}(f_2(s))\right)^{-1/\alpha}.
 \end{split}
 \]
Since $(f_1\circ f_2)'(1)=f_1'(1)f_2'(1)=\mu_2$, $\mu_1= f_1'(1)$ and $\mu_0=1$, the result holds true. Assume now that the desired identity holds for some $n\geq 2$. We show that it also holds for $n+1$,
  \[
 \begin{split}
 f_{0,n+1}(s)&=(f_1\circ \dots \circ f_n)(f_{n+1}(s))\\
&=1-\left(\frac{1}{\mu_n^{\alpha}(1-f_{n+1}(s))^\alpha}+g^{(\alpha)}_{0,n}(f_{n+1}(s))\right)^{-1/\alpha}\\
&=1-\left(\frac{1}{\mu_n^{\alpha}f_{n+1}'(1)^{\alpha}(1-s)^\alpha}+\frac{g^{(\alpha)}_{n+1}(s)}{\mu_n^{\alpha}}+g^{(\alpha)}_{0,n}(f_{n+1}(s))\right)^{-1/\alpha}.
 \end{split}
 \]
The result follows by noticing that $\mu_{n+1}^\alpha=\mu_n^{\alpha}f_{n+1}'(1)^{\alpha}$, and by the induction hypothesis.  More precisely, \[
\frac{g^{(\alpha)}_{n+1}(s)}{\mu_n^{\alpha}}+g^{(\alpha)}_{0,n}(f_{n+1}(s))=\frac{g^{(\alpha)}_{n+1}(s)}{\mu_n^{\alpha}}+\sum_{k=1}^n\frac{g^{(\alpha)}_{k}(f_{k,n}(f_{n+1}(s)))}{\mu_{k-1}^{\alpha}}=\sum_{k=1}^{n+1}\frac{g^{(\alpha)}_{k}(f_{k,n+1}(s))}{\mu_{k-1}^{\alpha}}.
\]
This completes the proof. 
\end{proof}

We next establish several properties of probability generating functions of the form  \eqref{eqSlack}.

\begin{lemma}\label{lem:propell}
Suppose that a probability generating function $f$ is of the form \eqref{eqSlack}, that is 
\begin{equation*}
	f(s)= 1- f'(1)(1-s) + C(1-s)^{1+\alpha}\ell(1-s), \qquad s\in[0,1].
\end{equation*}
Then, the function $x\mapsto \ell(x)$ is non-negative and differentiable on $(0,1]$; the function $
u\mapsto u^{\alpha}\ell(u)$ is non-decreasing; and the function $u\mapsto u^{\alpha-1}\ell(u)$ is non-increasing on  (0,1].
Consequently, for every $0<v\le u\le 1$,
\begin{equation}\label{eq:potter}
\left(\frac{v}{u}\right)^{1-\alpha}\le \frac{\ell(v)}{\ell(u)}\le \left(\frac{u}{v}\right)^{\alpha}.
\end{equation}
Moreover, the constant $C$ satisfies
		\[C <f'(1)\le 1+C\qquad \text{ and }\qquad (1+\alpha + \ell'(1)) C\le f'(1),
		\]
where  $\alpha+\ell'(1)> 0$. 
\end{lemma}

\begin{proof}
By convexity of $f$, we observe that $f'(s)(1-s)\leq 1-f(s)\leq f'(1)(1-s)$ for all $s\in[0,1]$. Then, by  \[s\mapsto\ell(1-s) = \frac{1}{C(1-s)^{1+\alpha}}[f(s)-1 +f'(1)(1-s)], \]
 is non-negative and differentiable on $s\in [0,1)$. Then $u\mapsto \ell(u)$ is non-negative and differentiable on $(0,1]$. For the second part, we differentiate to obtain
\[
\left(C (1-s)^\alpha \ell(1-s)\right)'
=\left( \frac{f(s)-1}{1-s}+f'(1)\right)'= \frac{f'(s)(1-s)+f(s)-1}{(1-s)^{2}}\leq 0,
\]
which implies that $s\mapsto C (1-s)^\alpha \ell(1-s)$ is non-increasing and $u\mapsto C u^\alpha \ell(u)$ is non-decreasing. Similarly, we differentiate equation \eqref{eqCl} to obtain
\[\begin{split}
\left(C (1-s)^{\alpha-1} \ell(1-s)\right)'
&= \left(\sum_{j=0}^\infty s^j\sum_{k>j}\mathbb{P}(\chi>k)\right)'=\sum_{j=1}^\infty j s^{j-1}\sum_{k>j}\mathbb{P}(\chi>k)\geq 0,
\end{split}\]
where $\chi$ is a r.v. with p.g.f.  $f$. Then, $s\mapsto C (1-s)^{\alpha-1} \ell(1-s)$ is non-decreasing and $u\mapsto C u^{\alpha-1} \ell(u)$ is non-increasing.
 The inequalities in \eqref{eq:potter} follow by comparing the values of the two functions at $v$ and at $u$.

To prove the remaining inequalities,  we note that
\[
\mathbb{P}(\chi=0)=f(0)=1-f'(1)+C\ell(1)=1-f'(1)+C\in [0,1),
\]
then, $C<f'(1)\le 1+C$. Further
\[\mathbb{P}(\chi=1)=f'(0)=f'(1) -(1+\alpha+\ell'(1))C  \in [0,1),\]
which implies $(1+\alpha + \ell'(1)) C\le f'(1)$. Combining the two preceding identities, we obtain
\begin{align*}
\alpha+\ell'(1)=\frac{f'(1)-f'(0)}{f'(1)+f(0)-1}-1=\frac{1-f(0)-f'(0)}{f'(1)+f(0)-1}
=\frac{\mathbb{P}(\chi\geq 2)}{C}>0.
\end{align*}
\end{proof}

Now, we analyse the map $s\mapsto x_n(s)$, $n\ge 1$ defined in \eqref{defxf}.
\begin{lemma}\label{lemmax}
For every $n\geq 1$, the map $s\mapsto x_n(s)$ 
is non-increasing on $[0,1)$, with $x_n(0)=C_n/f_n'(1)<1$ and $x_n(s)\to0$ as $s\uparrow1$. Moreover, 
\[\alpha\leq h(x_n(s))\leq \frac{\alpha}{1-x_n(s)}, \qquad \mbox{ for every } s\in[0,1).\]
\end{lemma}

\begin{proof}
The monotonicity of $x_n$ follows from $x_n(1-u)=(C_n/f_n'(1))\,u^{\alpha}\ell_n(u)$ for $u\in(0,1]$ and Lemma \ref{lem:propell}. By the same result, we have   $x_n(0)=C_n/f_n'(1)<1$. Additionally, by \eqref{defxf}, 
\[x_n(1-):=\lim_{s\rightarrow 1^-}x_n(s)=\lim_{s\rightarrow 1} \frac{1}{f'_n(1)}\left(\frac{f_n(s)-1}{1-s}+f_n'(1)\right)=0.\]
For the lower bound, we use that $h$ is an increasing function with $h(0)=\alpha$ and  $0=x_n(1-)\leq x_n(s)$.
For the upper bound, we observe 
\[h(x)=\frac{1-(1-x)^{\alpha}}{x(1-x)^{\alpha}}=\frac{(1-x)^{-\alpha}-1}{x}.\]
Since the mapping $y\mapsto y^{\alpha}$ is concave with $y=(1-x)^{-1}$, we obtain 
\[h(x)=\frac{(1-x)^{-\alpha}-1}{x}
\leq \frac{\alpha}{x}\left(\frac{1}{1-x}-1\right)=\frac{\alpha}{1-x}.\]
The result holds by evaluating $x=x_n(s)$.
\end{proof}	

Let us define the function
\[
\rho(u):=\sup_{n\ge1}\sup_{0<v\le \theta_n u}|1-\ell_n(v)/\ell_n(0)|, \qquad u\in(0,1],
\]
where  we recall  $\theta_n=(1+f_n'(1))^{-1}$. Observe that $\rho$ is a non-decreasing function. Then, condition \eqref{continuidaduniforme} is equivalent to  $\rho(u)\rightarrow 0$ as $u\rightarrow 0$.
In the next two lemmas, we show that under assumption \eqref{continuidaduniforme}, we can compare $g_n^{(\alpha)}(1)$  and $g_n^{(\alpha)}(s)$, $s\in[0,1]$.
By \eqref{eq:defg1n} and \eqref{eq:defg_n},
\begin{equation}\label{eq:gratio}
\frac{g_n^{(\alpha)}(s)}{g_n^{(\alpha)}(1)}=\frac{\ell_n(1-s)}{\ell_n(0)}\cdot\frac{h(x_n(s))}{\alpha},\qquad s\in[0,1),\quad n\ge1.
\end{equation}

\begin{lemma}\label{lemma4}
		Assume that \eqref{continuidaduniforme} holds. Then, there exists $c\in (0,1)$ such that
		\[c\,g_n^{(\alpha)}(1)\le g_n^{(\alpha)}(s)\le c^{-1}g_n^{(\alpha)}(1),\quad \qquad  \text{for } s\in[0,1] ,\quad n\ge1.\]
	\end{lemma}

\begin{proof}
By Lemma \ref{lemmax} and \eqref{eq:gratio},  the following inequalities hold
\begin{equation}\label{eqboundg}
\frac{\ell_n(1-s)}{\ell_n(0)}\leq\frac{g_n^{(\alpha)}(s)}{g_n^{(\alpha)}(1)}\leq \frac{\ell_n(1-s)}{\ell_n(0)}\cdot\frac{1}{(1-x_n(s))}, \quad s\in[0,1).
\end{equation}
In order to deduce our result, we split $[0,1)$ into 
two disjoint intervals. For the interval that includes zero we use equation \ref{eq:potter} to control the quantity in \eqref{eqboundg}, while on the interval close to one we use hypothesis \eqref{continuidaduniforme}. We begin with the latter.

Fix $u_0 \in (0,1]$ such that $\rho(u_0)\le 1/2$. Then,
\begin{equation}\label{eqlcotas}
\frac{1}{2}\leq \frac{\ell_n(s)}{\ell_n(0)}\leq \frac{3}{2},\qquad  \qquad \forall s\in[0,\theta_nu_0],\ n\geq 1.
\end{equation}
Since, by Lemma \ref{lemmax}, $x_n(1-\theta_nu_0)=\frac{C_n}{f_n'(1)}(\theta_nu_0)^\alpha\ell_n(\theta_nu_0)<1$,  we have 
\begin{equation}\label{eq:S2}
\frac{C_n\ell_n(0)}{f_n'(1)}\,(\theta_nu_0)^{\alpha}=x_n(1-\theta_n u_0)\frac{\ell_n(0)}{\ell_n(\theta_nu_0)}\leq 2 .
\end{equation}
Let $u_1:=6^{-1/\alpha}u_0$. Then, for any $n\geq 1$ and $s\in[1-\theta_nu_1,1]$,
\begin{equation}\label{eqx12}
0\leq x_n(s)=\frac{C_n}{f_n'(1)}(1-s)^\alpha\ell_n(1-s)\leq \frac{3}{2} \frac{C_n}{f_n'(1)}(\theta_n u_1)^\alpha\ell_n(0)\leq 3\left(\frac{u_1}{u_0}\right)^{\alpha}=\frac{1}{2},
\end{equation}
where for the second inequality we have used that the map $x\mapsto (1-x)^{\alpha}$ is decreasing and inequality  \eqref{eqlcotas}; and for the third inequality we have used \eqref{eq:S2}. Therefore, putting \eqref{eqboundg} \eqref{eqlcotas} and \eqref{eqx12} together, we deduce 
\begin{equation*}
 \qquad \frac{1}{2} \leq\frac{g_n^{(\alpha)}(s)}{g_n^{(\alpha)}(1)}\leq 3, \qquad n\geq 1 \mbox{ and } s\in[1-\theta_nu_1,1].
\end{equation*}

We now consider  $s\in[0,1-\theta_nu_1)$. We first assume that $f_n'(1)\le2$. By Lemma \ref{lem:propell} with $u=1-s$ and $v=\theta_nu_1$, we have
\begin{equation}\label{eqboundsu1}
\left(\frac{\theta_nu_1}{1-s}\right)^{\alpha}\frac{\ell_n(\theta_nu_1)}{\ell_n(0)}
\leq\frac{\ell_n(1-s)}{\ell_n(0)}\le\left(\frac{1-s}{\theta_nu_1}\right)^{1-\alpha}\frac{\ell_n(\theta_nu_1)}{\ell_n(0)}.
\end{equation}
Then, using that $\theta_n=(1+f_n'(1))^{-1}\geq 1/3$,  and \eqref{eqlcotas}, we obtain 
\begin{equation}\label{eq:otherboundell}
	\frac{1}{2}\left(\frac{u_1}{3}\right)^{\alpha}\le\frac{\ell_n(1-s)}{\ell_n(0)}\le\frac{3}{2}\left(\frac{3}{u_1}\right)^{1-\alpha}, \qquad s\in[0,1-\theta_nu_1].
\end{equation}
Next, we observe that $1-f_n(s)=f_n'(1)(1-s)(1-x_n(s)) $. Then, using that $\theta_n\geq 1/3$,  $x_n(1-\theta_nu_1)\leq 1/2$ from \eqref{eqx12},   and  that $f_n$ is  increasing, we get
\begin{equation}\label{eq:boundfn1}
\begin{split}
1-x_n(0)&=\frac{1-f_n(0)}{	f_n'(1)}\geq \frac{1-f_n(1-\theta_nu_1)}{	f_n'(1)}=\theta_n u_1 (1-x_n(1-\theta_n u_1))\geq  \frac{u_1}{6}.
\end{split}
\end{equation} 
Therefore, for $n\geq 1$,  with $f_n'(1)\leq 2$, and  $s\in[0,1-\theta_nu_1)$,  \eqref{eqboundg}, \eqref{eq:otherboundell}, and the monotonocity of $s\mapsto x_n(s)$ imply 
\[\frac{1}{2}\left(\frac{u_1}{3}\right)^{\alpha}\leq\frac{g_n^{(\alpha)}(s)}{g_n^{(\alpha)}(1)}\leq \frac{3}{2}\left(\frac{3}{u_1}\right)^{1-\alpha}\frac{6}{u_1}=3\left(\frac{3}{u_1}\right)^{2-\alpha}.\]

We now assume $f_n'(1)> 2$. Observe that $\theta_n f'_n(1)\geq 2/3$ and $\theta_nu_0\leq \theta_n\leq f_n'(1)^{-1}$. Let us  first  provide upper and lower bounds for $g_n^{(\alpha)}(1)$. 
Evaluating \eqref{eqSlack} at $s=1-1/f_n'(1)$ implies
\[
\frac{C_n\ell_n(f_n'(1)^{-1})}{f_n'(1)^{1+\alpha}}
=f_n\left(1-\frac{1}{f_n'(1)}\right)
=\e\left[\left(1-\frac{1}{f_n'(1)}\right)^{\chi_1^{(n)}}\right]
\geq\left(1-\frac{1}{f_n'(1)}\right)^{f_n'(1)}\geq\frac{1}{4},
\]
where in the first inequality we have used Jensen's inequality to  the convex map $k\mapsto(1-f_n'(1)^{-1})^k$, and for the last inequality we have used that the map $x\mapsto(1-1/x)^x$ is increasing on $(1,\infty)$ and compared the valued at $f'_n(1)$ and $2$.
Since $\theta_nu_0\leq f_n'(1)^{-1}$, equation \eqref{eq:potter} with $u=f_n'(1)^{-1}$ and $v=\theta_nu_0$,  and the previous inequality imply 
\[
C_n\ell_n(\theta_nu_0)
\geq C_n\ell_n(f_n'(1)^{-1})
(f_n'(1)\theta_nu_0)^{1-\alpha}\,\geq\frac{f_n'(1)^{2}}{4}\,(\theta_nu_0)^{1-\alpha}.
\]
Using $\theta_n f'_n(1)\geq 2/3$, the previous inequality, \eqref{eqlcotas}, and \eqref{eq:S2}, we conclude
\[
\frac{\alpha}{6}\left(\frac{2u_0}{3}\right)^{1-\alpha}
\leq \frac{\alpha}{6}(f_n'(1)\theta_n u_0)^{1-\alpha}
\leq  g_n^{(\alpha)}(1)=\frac{\alpha\,C_n\ell_n(0)}{f_n'(1)^{1+\alpha}}
\leq\frac{2\alpha}{(f_n'(1)\theta_n u_0)^{\alpha}}\leq2\alpha\left(\frac{3}{2u_0}\right)^{\alpha}.
\]

We next study $g_n^{(\alpha)}(s)/g_n^{(\alpha)}(1)$ for  $s\in[0,1-\theta_nu_1)$.
The monotonicity of $f_n$ and $x_n$, and \eqref{eq:boundfn1} give \[1-f_n(s)\geq1-f_n(1-\theta_nu_1)\ge f_n'(1)\theta_nu_1(1-x_n(\theta_nu_1))\geq \frac{f_n'(1)\theta_nu_1}{2} \geq \frac{u_1}{3},\] 
implying, by \eqref{shapefunction} and \eqref{eq:defg_n}, that 
\[
\frac{g_n^{(\alpha)}(s)}{g_n^{(\alpha)}(1)}\le\frac{1}{g_n^{(\alpha)}(1)(1-f_n(s))^{\alpha}}\le\left(\frac{3}{u_1}\right)^{\alpha}\frac{6}{\alpha}\left(\frac{3}{2u_0}\right)^{1-\alpha}.
\]
When  $f_n'(1)(1-s)\ge2$, by using that $(1-f_n(s))\leq 1$, we have 
\[
\frac{g_n^{(\alpha)}(s)}{g_n^{(\alpha)}(1)}=\frac{1}{g_n^{(\alpha)}(1)(1-f_n(s))^\alpha}-\frac{1}{g_n^{(\alpha)}(1)(f_n'(1)(1-s))^\alpha}\geq
\frac{1-2^{-\alpha}}{2\alpha}\left(\frac{2u_0}{3}\right)^{\alpha}.
\]
When $f_n'(1)(1-s)<2$, by using  \eqref{eqboundg}, \eqref{eqlcotas},  \eqref{eqboundsu1} and that 
$\theta_n(1-s)^{-1}\geq 1/3$, we obtain
\begin{equation*}
	\begin{split}	\frac{g_n^{(\alpha)}(s)}{g_n^{(\alpha)}(1)}\geq \frac{\ell_n(1-s)}{\ell_n(0)}\geq \left(\frac{\theta_nu_1}{1-s}\right)^{\alpha}\frac{\ell_n(\theta_nu_1)}{\ell_n(0)}\geq \frac{1}{2}\left(\frac{u_1}{3}\right)^{\alpha}.
	\end{split}
\end{equation*}

We conclude our claim by taking 
\[
c:=\min\left\{\frac13,\ \frac12\left(\frac{u_1}{3}\right)^{\alpha},\ \frac13\left(\frac{u_1}{3}\right)^{2-\alpha},\ \frac{1-2^{-\alpha}}{2\alpha}\left(\frac{2u_0}{3}\right)^{\alpha},\frac{\alpha}{6}\left(\frac{2u_0}{3}\right)^{1-\alpha}\left(\frac{u_1}{3}\right)^{\alpha}\right\},
\]
for each of the cases.
\end{proof}

\begin{lemma}\label{lemma5}
Assume that \eqref{continuidaduniforme} holds.
Then, for any  	$\varepsilon\in(0,1)$, 
there exists $\eta_\varepsilon\in(0,1)$ such that 
\[	\sup_{s\in[1-\theta_n\eta_\varepsilon,1]} 	
|g_n^{(\alpha)}(s)-g_n^{(\alpha)}(1)|\le\varepsilon\,g_n^{(\alpha)}(1),
\qquad \forall n\ge1.
\]
Moreover, $x_n( 1-\theta_n\eta_\varepsilon)\leq 1/2$, for $n\geq 1$.	
\end{lemma}	

\begin{proof}
Let $\varepsilon\in(0,1)$ and  $\delta:=\varepsilon/3$. 
Fix $u_0,u_1\in(0,1]$ as in the proof of Lemma \ref{lemma4}. Since $h$ is continuous
at $0$ with $h(0)=\alpha$ and $\rho(u)\rightarrow0$ as $u\rightarrow 0$, we can choose $\eta_\varepsilon\in(0,u_1]$ such that
\begin{equation}\label{eqcotas}
\rho(\eta_\varepsilon)\le\delta,
\qquad
3\Big(\frac{\eta_\varepsilon}{u_1}\Big)^{\alpha}\leq\frac{1}{2}
\qquad\text{and}\qquad
h\Big(3\Big(\frac{\eta_\varepsilon}{u_1}\Big)^{\alpha}\Big)\le\alpha(1+\delta).
\end{equation}
Since $\rho$ is a non-decreasing function,
\begin{equation}\label{eq:boundell}
1-\delta\le\frac{\ell_n(1-s)}{\ell_n(0)}\le1+\delta, \qquad n\ge1, \mbox{ and }s\in[1-\theta_n\eta_\varepsilon,1] .
\end{equation}
 By Lemma \ref{lemmax}, $s\mapsto x_n(s)$ is monotone and satisfies $x_n<1$. Hence, by \eqref{defxf} and \eqref{eqlcotas}, for every $n\geq 1$ and $s\in[1-\theta_n\eta_\varepsilon,1]$ we have 
\begin{equation*}\label{eqcotas2}
0\leq x_n(s)\le x_n(1-\theta_n\eta_\varepsilon)
=x_n(1-\theta_n u_1)\frac{x_n(1-\theta_n\eta_\varepsilon)}{x_n(1-\theta_nu_1)}\leq
\Big(\frac{\eta_\varepsilon}{u_1}\Big)^{\alpha}\frac{\ell_n(\theta_n\eta_\varepsilon)}{\ell_n(\theta_nu_1)}\leq 3\Big(\frac{\eta_\varepsilon}{u_1}\Big)^{\alpha}.
\end{equation*}
We use that $h$ is monotone with $h(0)=\alpha$ together with \eqref{eq:gratio}, \eqref{eqcotas} and \eqref{eq:boundell}, to conclude
\[
1-\varepsilon\le 1-\delta\le
\frac{g_n^{(\alpha)}(s)}{g_n^{(\alpha)}(1)}
\le(1+\delta)^2\le 1+\varepsilon, \qquad \qquad n\geq 1, \ s\in[1-\theta_n\eta_\varepsilon,1].
\]
Finally,
the bound on $x_n(s)$ above and \eqref{eqcotas} imply
$
x_n(1-\theta_n\eta_\varepsilon)\leq 3\eta_\varepsilon^{\alpha}u_1^{-\alpha}\leq 1/2.$
\end{proof}

We now extend the previous lemma to the functions $g_{0,n}(s)$,  $s\in[0,1]$.

\begin{lemma}\label{lemmag0nboundedl}
Assume that conditions \eqref{continuidaduniforme} and \eqref{eqCriticalACl} hold. Then,
\begin{equation*}
\sup_{0\le s\le 1}\left|g_{0,n}^{(\alpha)}(s)-g_{0,n}^{(\alpha)}(1)\right|=o\left(g_{0,n}^{(\alpha)}(1) \right), \qquad \textrm{as}\quad n\to \infty.
\end{equation*}
\end{lemma}

\begin{proof}
Fix $\varepsilon\in(0,1)$ and let $\eta_\varepsilon$ be as in Lemma \ref{lemma5}. 
For $n\ge1$, define
\[
r:=\min\{k\le n: f_{k,n}(0)\le 1-\theta_k\eta_\varepsilon\}.
\]
The set is non-empty since $f_{n,n}(0)=0\le 1-\theta_n\eta_\varepsilon$.
Then,  for any $k<r$ and $s\in[0,1]$ we have $1-\theta_k\eta_\varepsilon<f_{k,n}(0)\le f_{k,n}(s)\le1$, and by Lemma \ref{lemma5}, \[|g_k^{(\alpha)}(f_{k,n}(s))-g_k^{(\alpha)}(1)|\le\varepsilon g_k^{(\alpha)}(1).\]
Additionally, from Lemma \ref{lemma4}, we know that for every $k\leq n$ and $s\in[0,1]$,
\begin{equation*}
|g_k^{(\alpha)}(f_{k,n}(s))-g_k^{(\alpha)}(1)|\le(1+c^{-1})g_k^{(\alpha)}(1),
\end{equation*}
where $c$ is as in Lemma \ref{lemma4}.
Hence, by Lemma \ref{Lemmag0n} and the triangle inequality,
\begin{equation*}
\left|g_{0,n}^{(\alpha)}(s)-g_{0,n}^{(\alpha)}(1)\right|\le\varepsilon\,g_{0,n}^{(\alpha)}(1)+\left(1+\frac1c\right)\sum_{k=r}^n\frac{g_k^{(\alpha)}(1)}{\mu_{k-1}^{\alpha}}, \qquad s\in[0,1].
\end{equation*}

Now, we analyse the second term on the right-hand side of the previous inequality. By Lemma \ref{lemma4}, the expression of $g_{r-1,n}^{(\alpha)}(0)$ given in Lemma \ref{Lemmag0n}, and the definition of the $\alpha$-shape function of $f_{r-1,n}$, we deduce 
\[
\sum_{k=r}^n\frac{g_k^{(\alpha)}(1)}{\mu_{k-1}^{\alpha}}\le\frac1c\sum_{k=r}^n\frac{g_k^{(\alpha)}(f_{k,n}(0))}{\mu_{k-1}^{\alpha}}=\frac{g_{r-1,n}^{(\alpha)}(0)}{c\,\mu_{r-1}^{\alpha}}\le\frac{1}{c\,\mu_{r-1}^{\alpha}(1-f_{r-1,n}(0))^{\alpha}}.
\]
By the definition of $r$ and the monotonicity of  $f_r$, we see   \[f_{r-1,n}(0)=f_r(f_{r,n}(0))\le f_r(1-\theta_r\eta_\varepsilon).\] Therefore, by the definition of $x_r(s)$ and Lemma \ref{lemma5}, we obtain 
\[1-f_r(1-\theta_r\eta_\varepsilon)=f_r'(1)\theta_r\eta_\varepsilon(1-x_r(1-\eta_\varepsilon\theta_r))\geq \frac{1}{2}f_r'(1)\theta_r\eta_\varepsilon=\frac{\eta_\varepsilon}{2}\frac{f_r'(1)}{1+f_r'(1)}.
\]
Since $f_r'(1)>0$ and $\alpha\in(0,1]$, we have $(1+f_r'(1))^{\alpha}\le 1+f_r'(1)^{\alpha}$. Combining this with $\mu_r=f_r'(1)\,\mu_{r-1}$, we conclude that
\[
\sum_{k=r}^n\frac{g_k^{(\alpha)}(1)}{\mu_{k-1}^{\alpha}}
\le\frac{1}{c}\left(\frac{2}{\eta_\varepsilon}\right)^{\alpha}\left(\frac{1}{\mu_{r-1}^{\alpha}}+\frac{1}{\mu_{r}^{\alpha}}\right).
\]
Consequently, it remains to show that, for every $\tilde\varepsilon>0$, there exists $n_0\ge1$ such that 
\begin{equation}\label{eq:boundrnl}
\frac{1}{\mu_j^{\alpha}}\le\tilde\varepsilon\, g_{0,n}^{(\alpha)}(1), \qquad \mbox{ for all } n\ge n_0 \mbox{ and } 0\le j\le n.
\end{equation}
With this in hand, and taking $\tilde\varepsilon:=\varepsilon\,\eta_\varepsilon^{\alpha}$ (recall that $\eta_\varepsilon$ is fixed once $\varepsilon$ is), we get, for $n\ge n_0$,
\[
\sup_{0\le s\le1}\left|g_{0,n}^{(\alpha)}(s)-g_{0,n}^{(\alpha)}(1)\right|\le\varepsilon\left(1+\frac{2^{1+\alpha}}{c}\Big(1+\frac1c\Big)\right)g_{0,n}^{(\alpha)}(1).
\]
Let us show \eqref{eq:boundrnl}. By the second condition in \eqref{eqCriticalACl}, there exists $J\ge1$ such that  for all $j\ge J$ we have $\mu_j^{-\alpha}\le\tilde\varepsilon g_{0,j}^{(\alpha)}(1)$; since the sequence $\{g_{0,n}^{(\alpha)}(1)\}_{n\ge1}$ is non-decreasing, this gives $\mu_j^{-\alpha}\le\tilde\varepsilon g_{0,n}^{(\alpha)}(1)$ if  $n\ge j\ge J$. By the first condition in \eqref{eqCriticalACl} and the fact that $\max_{0\le j<J}\mu_j^{-\alpha}<\infty$, there exists $n_0\ge J$ such that $\max_{0\le j<J}\mu_j^{-\alpha}\le\tilde\varepsilon g_{0,n}^{(\alpha)}(1)$ for all $n\ge n_0$, which proves \eqref{eq:boundrnl}. This concludes the proof.
\end{proof}

We have all the ingredients to prove Theorem \ref{theo:Yaglomexaml}. 

\begin{proof}[Proof of Theorem \ref{theo:Yaglomexaml}]
Assume \eqref{continuidaduniforme}. \textit{Part (a)}.
If \eqref{eqCriticalACl} holds, then, by Lemma \ref{lemmag0nboundedl}, $g^{(\alpha)}_{0,n}(0)\sim g^{(\alpha)}_{0,n}(1)\to\infty$ as $n\to\infty$, and
 \eqref{eq:survexact} implies  that $\Pro{Z_n>0}\to0$ and $\mathbb{E}[Z_n\mid Z_n>0]\to\infty$ as $n\to \infty$.

Conversely, if $\mathbb{E}[Z_n\mid Z_n>0]\to\infty$, then $\mu_n^\alpha g^{(\alpha)}_{0,n}(1)\ge c \mu_n^\alpha g^{(\alpha)}_{0,n}(0)\to\infty$ as $n\to \infty$, which is the second condition in \eqref{eqCriticalACl}. The sequence $\{g^{(\alpha)}_{0,n}(1)\}_{n\ge1}$ is non-decreasing; if it
 were bounded, then we would have $\mu_n\to\infty$ as $n\to \infty$ and $\sup_n g^{(\alpha)}_{0,n}(0)<\infty$, so that, by \eqref{eq:survexact}, $\Pro{Z_n>0}$ would not converge to $0$. Therefore, conditions \eqref{eqCriticalACl} hold. 
 
 In this case,  $d_n^{\alpha}=\mu_n^{\alpha}g^{(\alpha)}_{0,n}(1)$, and \eqref{eq:survexact} yields $\mathbb{E}[Z_n \mid Z_n>0]\sim d_n$ and $\Pro{Z_n>0}\sim g^{(\alpha)}_{0,n}(1)^{-1/\alpha}=\mu_n/d_n$ as $n\to \infty$.

 \textit{Part (b).}  Now, fix $\lambda>0$. By Lemma \ref{Lemmag0n}, we have 
\[
\begin{split}
	\mathbb{E}\left[1-e^{-\lambda \frac{Z_n}{d_n}}\Big| Z_n>0\right]&
=\frac{1-f_{0,n} (e^{-\frac{\lambda}{d_n}})}{1-f_{0,n}(0)}
=\left(\frac
{\frac{1}{\mu_n^{\alpha}}+g_{0,n}^{(\alpha)}(0)}{\frac{1}{\mu_n^{\alpha}\left(1-e^{-\frac{\lambda}{d_n}}\right)^\alpha }+g_{0,n}^{(\alpha)}\left(e^{-\frac{\lambda}{d_n}}\right)}\right)^{1/\alpha}.
\end{split}
\]
Now, we divide and multiply every term by $g_{0,n}^{(\alpha)}(1)$,  to obtain 
\[
\begin{split}
	\mathbb{E}\left[1-e^{-\lambda \frac{Z_n}{d_n}}\Big| Z_n>0\right]
&=\left(\frac
	{\frac{1}{g_{0,n}^{(\alpha)}(1)\mu_n^{\alpha}}+\frac{g_{0,n}^{(\alpha)}(0)}{g_{0,n}^{(\alpha)}(1)}}{\frac{1}{g_{0,n}^{(\alpha)}(1)\mu_n^{\alpha}\left(1-e^{-\frac{\lambda}{d_n}}\right)^\alpha }+\frac{g_{0,n}^{(\alpha)}\left(e^{-\frac{\lambda}{d_n}}\right)}{g_{0,n}^{(\alpha)}(1)}}\right)^{1/\alpha}\\
	& = \left(\frac
{\frac{1}{d_n^{\alpha}}+\frac{g_{0,n}^{(\alpha)}(0)}{g_{0,n}^{(\alpha)}(1)}}{\frac{1}{d_n^{\alpha}\left(1-e^{-\frac{\lambda}{d_n}}\right)^\alpha }+\frac{g_{0,n}^{(\alpha)}\left(e^{-\frac{\lambda}{d_n}}\right)}{g_{0,n}^{(\alpha)}(1)}}\right)^{1/\alpha}.
\end{split}
\]
By the criticality condition $d_n\rightarrow\infty$ as $n\to \infty$ and therefore  $d_n^{\alpha}\left(1-e^{-\frac{\lambda}{d_n}}\right)^\alpha \to \lambda^{\alpha}$ as $n\to \infty$. Further, from Lemma \ref{lemmag0nboundedl}, we deduce that $\frac{g_{0,n}^{(\alpha)}(s)}{g_{0,n}^{(\alpha)}(1)} \to 1$,  as $n\to \infty$, uniformly in $s\in [0,1]$. Therefore,  
\[
\begin{split}
	\mathbb{E}\left[1-e^{-\lambda \frac{Z_n}{d_n}}\Big| Z_n>0\right]
			&\xrightarrow[n\to\infty]{}  \left(\frac{1}{1+\lambda^{-\alpha}}\right)^{1/\alpha},
		\end{split}
		\]
which allows us to conclude.
	\end{proof}

\section{Appendix}
The next proposition gives a sufficient condition, stated in terms of the tails of the offspring distributions, under which assumption \eqref{continuidaduniforme} holds.
\begin{proposition}\label{prop:tails}
Let $\alpha\in(0,1)$ and let $(\chi^{(n)}_i,\ i,n\ge1)$ be a varying environment, that is, for each $n$ the variables $(\chi^{(n)}_i)_{i\ge1}$ are i.i.d.\ copies of a random variable $\chi^{(n)}$ with mean $m_n:=\mathbb{E}[\chi^{(n)}]\in(0,\infty)$.
Assume that there exist constants $c_n\in(0,\infty)$, $n\ge1$, such that
\begin{equation}\label{eq:T1}
\lim_{K\to\infty}\ \sup_{n\ge1}\ \sup_{k\ge K(1+m_n)}
\left|\frac{k^{1+\alpha}}{c_n}\mathbb{P}\big(\chi^{(n)}>k\big)-1\right|=0,
\end{equation}
and
\begin{equation}\label{eq:T2}
\sup_{n\ge1}\ \frac{(1+m_n)^{\alpha}\,\mathbb{E}\big[(\chi^{(n)}-1)^+\big]}{c_n}<\infty.
\end{equation}
Then, for every $n\ge1$, the generating function $f_n(s)=\mathbb{E}\big[s^{\chi^{(n)}}\big]$ is of the form \eqref{eqSlack}, with
\[
C_n\,\ell_n(0)=\frac{\Gamma(1-\alpha)}{\alpha}\,c_n,
\quad \qquad f_n'(1)=m_n,
\]
and assumption \eqref{continuidaduniforme} holds.
\end{proposition}

Condition \eqref{eq:T1} requires the tail of the $n$-th offspring distribution to be close to $c_nk^{-(1+\alpha)}$, uniformly in $n$, beyond a level of order $1+m_n$.  

\begin{proof}
Fix $n\ge1$ and introduce 
\[
T^{(n)}_j:=\sum_{k>j}\mathbb{P}(\chi^{(n)}>k)\qquad \textrm{for}\quad j\ge0.
\] Thus $j\mapsto T^{(n)}_j$ is non-increasing and $T_0^{(n)}=\mathbb{E}[(\chi^{(n)}-1)^+]=C_n>0$. The identity displayed in \eqref{eqCl} holds for every generating function with  finite mean, and reads
\begin{equation}\label{eq:cell}
C_n\ell_n(v)=v^{1-\alpha}\sum_{j\ge0}(1-v)^jT^{(n)}_j,\qquad v\in(0,1].
\end{equation}
Let
\[
\varrho(K):=\sup_{n\ge1}\ \sup_{k\ge K(1+m_n)}
\left|\frac{k^{1+\alpha}}{c_n} \mathbb{P}\big(\chi^{(n)}>k\big) -1\right|.
\]
We also let $B$ denote the supremum in \eqref{eq:T2}, and set
\[
S(v):=v^{1-\alpha}\sum_{j\ge1}(1-v)^jj^{-\alpha}, \qquad\quad \kappa(u):=\sup_{0<v\le u}\left|\frac{S(v)}{\Gamma(1-\alpha)}-1\right|,\qquad u, v\in(0,1].
\]
The sequence $(j^{-\alpha}, j\ge1)$, is non-negative and decreasing. Hence, by \cite[Corollary 1.7.3]{BGT}, with $\rho=1-\alpha$, $\ell\equiv1$ and $c=\Gamma(1-\alpha)$
	$$\sum_{j\ge1}(1-v)^jj^{-\alpha}\sim\Gamma(1-\alpha)\,v^{\alpha-1},\qquad v\downarrow0.$$
	Thus $S(v)\to\Gamma(1-\alpha)$ as $v\downarrow0$, and so $\kappa(u)\to0$ as $u\downarrow0$.
By \eqref{eq:T1} we can fix $K\ge1$ with $\varrho(K)<1$. For each $n\ge 1$, set $J_n:=\lceil K(1+m_n)\rceil\ge1$. For every $k> J_n$, we have
\[
(1-\varrho(K))\,c_n\,k^{-(1+\alpha)} \le \mathbb{P}(\chi^{(n)}>k)\le (1+\varrho(K))\,c_n\,k^{-(1+\alpha)}.
\]
Combining this with
 \[
 \frac{(j+1)^{-\alpha}}{\alpha}\le\sum_{k>j}k^{-(1+\alpha)}\le \frac{j^{-\alpha}}{\alpha}, \qquad j \ge 1,
 \] 
 we obtain
\[
\big(1-\varrho(K)\big)\frac{c_n}{\alpha}\,(j+1)^{-\alpha}\le T^{(n)}_j\le \big(1+\varrho(K)\big)\frac{c_n}{\alpha}\,j^{-\alpha},\qquad j\ge J_n.
\]
Since $T^{(n)}_j\le C_n$ for $j<J_n$, combining with the previous inequality and \eqref{eq:cell}, we get, for $v\in(0,1]$,
	\begin{equation}\label{upperboundapp}
		\begin{split}
		C_n\ell_n(v)&= v^{1-\alpha}\sum_{j<J_n}(1-v)^jT^{(n)}_j + v^{1-\alpha}\sum_{j\ge J_n}(1-v)^jT^{(n)}_j \\ & \le  v^{1-\alpha}J_nC_n+\big(1+\varrho(K)\big)\frac{c_n}{\alpha}\,S(v).
	\end{split}
\end{equation}
In the other direction, since $(1-v)^j\ge(1-v)^{j+1}$ and 
\[
\sum_{i=1}^{J_n}i^{-\alpha}\le \frac{J_n^{1-\alpha}}{(1-\alpha)},
\]
we obtain
\begin{equation}\label{lowerboundapp}
C_n\ell_n(v)\ge\big(1-\varrho(K)\big)\frac{c_n}{\alpha}\,v^{1-\alpha}\sum_{i>J_n}(1-v)^{i}i^{-\alpha}\ge\big(1-\varrho(K)\big)\frac{c_n}{\alpha}\left(S(v)-\frac{(vJ_n)^{1-\alpha}}{1-\alpha}\right).
\end{equation} 
Letting $v\downarrow0$ and then $K\to\infty$ in these two bounds, we obtain 
\[
C_n\ell_n(v)\to\frac{\Gamma(1-\alpha)c_n}{\alpha}\qquad \textrm{as}\quad v\downarrow0.
\] 
Hence $\ell_n(0)\in(0,\infty)$, so that $f_n$ is of the form \eqref{eqSlack}, and $C_n\ell_n(0)=\Gamma(1-\alpha)c_n/\alpha$.

Take now $v=\theta_n u$ with $u\in(0,1]$ and $\theta_n=(1+m_n)^{-1}$. Since $K(1+m_n)=K/\theta_n\ge1$, we have $J_n\le2K/\theta_n$, hence $J_n v \le2Ku$ and, by \eqref{eq:T2}, 
\[
v^{1-\alpha}J_nC_n\le 2K \theta_n^{-\alpha} u^{1-\alpha}C_n\le 2BKu^{1-\alpha}c_n.
\]
Dividing the inequalities in \eqref{upperboundapp} and  \eqref{lowerboundapp}, together with the two bounds obtained above by  $C_n\ell_n(0)$ and using $v\le u$, we arrive at
\[
\begin{split}
(1-\rho(K))\left(1-\kappa(u)-\frac{(2Ku)^{1-\alpha}}{(1-\alpha)\Gamma(1-\alpha)}\right)& \le\frac{\ell_n(\theta_n u)}{\ell_n(0)}\\
&\le(1+\rho(K))(1+\kappa(u))+\frac{2\alpha BKu^{1-\alpha}}{\Gamma(1-\alpha)}.
\end{split}
\]
These bounds do not depend on $n$. Given $\varepsilon>0$, we first choose $K$ such that $\rho(K)\le\varepsilon$ and then $u_\varepsilon\in(0,1]$ such that $\kappa(u_\varepsilon)\le\varepsilon$ and $Ku_\varepsilon^{1-\alpha}$ is small enough; then 
\[
\sup_{n\ge 1}\left|1-\frac{\ell_n(\theta_n u)}{\ell_n(0)}\right|\le C_0\,\varepsilon,
\]
 for all $u\in(0,u_\varepsilon]$, for some constant $C_0$ depending only on $\alpha$ and $B$. This is \eqref{continuidaduniforme} and the proof is now completed.
\end{proof}

We conclude this appendix with a Pareto example that satisfies the conditions of Proposition \ref{prop:tails}, illustrating the applicability of our result.

Let $q_n\in(0,1]$ and $b_n>0$, $n\ge1$. Suppose that the offspring distribution of generation $n$ is a discretised Pareto distribution with scale $b_n$, modified at $0$, that is 
\[
\mathbb{P}\big(\chi^{(n)}>k\big)=q_n\left(1+\frac{k}{b_n}\right)^{-(1+\alpha)} ,\qquad k\ge0.
\]
Then $\mathbb{P}\big(\chi^{(n)}>k\big)\sim q_nb_n^{1+\alpha}k^{-(1+\alpha)}$ as $k\rightarrow \infty$ and  $c_n=q_nb_n^{1+\alpha}$.
Moreover from straightforward computations, it is clear
\begin{equation}\label{eq:means}
\frac{q_nb_n}{\alpha}\le m_n\le q_n\Big(1+\frac{b_n}{\alpha}\Big)\qquad\mbox{and}\qquad \mathbb{E}\big[(\chi^{(n)}-1)^+\big]\le\frac{q_nb_n}{\alpha}.
\end{equation}
Suppose that $q_*:=\inf_{n\ge 1}q_n>0$ and $b_*:=\inf_{n\ge 1}b_n>0$. 
Then \eqref{eq:T1} holds, because 
\[
\frac{k^{1+\alpha}}{c_n}\mathbb{P}(\chi^{(n)}>k)=\left(1+\frac{b_n}{k}\right)^{-(1+\alpha)}\in\left[1-(1+\alpha)\frac{b_n}{k},1\right]
\] and 
\[
\frac{b_n}{k}\le\frac{\alpha}{q_*K}\qquad\textrm{ for }\qquad k\ge K(1+m_n).
\]
Moreover \eqref{eq:T2} also  holds, because 
\[
\frac{(1+m_n)^{\alpha}\,\mathbb{E}[(\chi^{(n)}-1)^+]}{c_n}\le\frac{1}{\alpha}\left(\frac{1+m_n}{b_n}\right)^{\alpha}\le\frac{1}{\alpha}\left(\frac{2}{b_*}+\frac{1}{\alpha}\right)^{\alpha}.
\] 
By Proposition \ref{prop:tails}, assumption \eqref{continuidaduniforme} holds. Moreover, $g_n^{(\alpha)}(1)=\Gamma(1-\alpha)c_n/m_n^{1+\alpha}$ is bounded above and below by positive constants that do not depend on $n$, so that the criticality conditions \eqref{eqCriticalACl} hold if and only if
\[
\sum_{k=1}^{n}\frac{1}{\mu_{k-1}^\alpha}\longrightarrow \infty \qquad \textrm{and} \qquad \mu_n^\alpha\sum_{k=1}^{n}\frac{1}{\mu_{k-1}^\alpha}\longrightarrow \infty, \qquad n\to \infty
\]
For instance, if $\sup_{n\ge 1}b_n<\infty$ and $q_n$ is chosen so that $m_n=1$ for every $n$. Then, by \eqref{eq:means} $q_n\ge(1+b_n/\alpha)^{-1}$ is bounded away from $0$, the process is critical and Theorem \ref{theo:Yaglomexaml} applies, with $d_n$ is of order $n^{1/\alpha}$.

\section*{Acknowledgements}
Part of this work was carried out while JCP was undertaking a sabbatical visit at the University of Warwick, supported by the
EPSRC Programme Grant EP/W026899/2 (MaThRad). All authors gratefully acknowledge the support of the New Zealand Aotearoa Royal Society Te Ap\=arangi Marsden Fund (22-UOA-052) and   Secihti, Mexico (CF-2023-I-2566). 

\section*{AI Disclosure}
All results, arguments and proofs in this paper were conceived and written by the authors. During the preparation of the manuscript, the authors used Claude (Anthropic) to proofread the mathematical arguments. In doing so, Claude identified an error in one of the estimates. Correcting it required modifying part of the proof, but it did not change the statements of the results or the overall strategy of the argument. The authors verified the error, carried out the corrections, and checked the revised proof independently of the tool. The authors take full responsibility for the content of the manuscript.

\bibliographystyle{abbrv}

\begin{thebibliography}{10}
	
	


\bibitem{AlsmeyerHoang}
G. Alsmeyer and V.H. Hoang. Power-fractional distributions and branching processes. Preprint, arXiv:2503.18563, 2025.


\bibitem{BGT}
N.~H. Bingham, C.~M. Goldie, and J.~L. Teugels.
\newblock {\em Regular variation}, volume~27 of {\em Encyclopedia of Mathematics and its Applications}.
\newblock Cambridge University Press, Cambridge, 1987.


	\bibitem{CardonaPalau}
	N.~Cardona-Tob\'{o}n and S.~Palau.
	\newblock Yaglom's limit for critical {G}alton-{W}atson processes in varying
	environment: a probabilistic approach.
	\newblock {\em Bernoulli}, 27(3):1643--1665, 2021.
	



\bibitem{kersting2020unifying}
G.~Kersting.
\newblock A unifying approach to branching processes in a varying environment.	\newblock {\em Journal of Applied Probability}, 57(1):196--220, 2020.

\bibitem{kersting2017discrete}
	G.~Kersting and V.~A. Vatutin.
	\newblock {\em Discrete time branching processes in random environment}.
	\newblock ISTE, London; John Wiley \& Sons, Hoboken, NJ, 2017.
	

	\bibitem{macphee1983galton}
	I.~M. MacPhee and H.-J. Schuh.
	\newblock A {G}alton-{W}atson branching process in varying environments with
	essentially constant offspring means and two rates of growth.
	\newblock {\em Australian Journal of Statistics}, 25(2):329--338, 1983.

\bibitem{lindosag}
S.~Sagitov and A.~Lindo.
\newblock A special family of {G}alton--{W}atson processes with explosions.
\newblock In I.~del Puerto et al., editors, {\em Branching Processes and Their Applications}, volume 219 of {\em Lecture Notes in Statistics}, pages 237--254. Springer, Cham, 2016.


	\bibitem{SZ}
	S.~Sagitov and Y.~Zhumayev.
	\newblock {G}alton--{W}atson theta-processes in a varying environment.
	\newblock {\em Stochastics and Quality Control}, 39(1):25--39, 2024.

	\bibitem{slack1968branching}
	R. S. Slack.
	\newblock A branching process with mean one and possibly infinite variance.
	\newblock {\em Zeitschrift für Wahrscheinlichkeitstheorie und Verwandte Gebiete}, 9:139--145, 1968.


	
	
\end{thebibliography}

\end{document}